\documentclass[11pt,a4paper]{article}
\usepackage{epsf,epsfig,amsfonts,amsgen,amsmath,amstext,amsbsy,amsopn,amsthm,lineno}
\usepackage{color}
\usepackage{graphicx}
\usepackage{subfigure}
\usepackage{epstopdf}
\usepackage{authblk}
\usepackage{cite}
\usepackage{amsmath,amssymb,amsmath,amsfonts,amscd}
\usepackage{indentfirst,graphicx,epstopdf}
\usepackage{psfrag,ifpdf, enumerate}
\usepackage{caption}
\usepackage{color}
\usepackage[bookmarksnumbered, plainpages]{hyperref}
\usepackage[noend]{algpseudocode}
\usepackage{algorithmicx,algorithm}
\usepackage{psfrag}
\usepackage{color}
\usepackage{enumerate}
\usepackage{epstopdf}
\usepackage{amsmath}
\usepackage{tikz}
\usepackage{subcaption}

\newtheorem{theorem}{Theorem}[section]

\newtheorem{prop}{Proposition}[section]
\newtheorem{lemma}{Lemma}[section]
\newtheorem{cor}{Corollary}[section]
\newtheorem{fact}{Fact}

\theoremstyle{definition}
\newtheorem{definition}{Definition}
\newtheorem{claim}{Claim}

\newtheorem{remark}[claim]{Remark}
\newtheorem{conjecture}{Conjecture}

\newcommand{\dd}{\mathrm{d}}
\newcommand{\pr}{\lambda}
\title{\Large Some advances on the Kohayakawa-Nagle-R\"odl-Schacht conjecture}

\date{May 2026}
\begin{document}
\date{}
\author[1,2]{\small Ruonan Li\thanks{Supported by the National Natural Science Foundation of China (No.12571378, No. 12131013). Email:~\tt rnli@nwpu.edu.cn}}
\affil[1]{School of Mathematics and Statistics,
Northwestern Polytechnical University,
Xi'an, Shaanxi, 710129, P.R.~China}
\affil[2]{Xi'an-Budapest Joint Research Center for Combinatorics\\
Northwestern Polytechnical University, Xi'an, Shaanxi, 710129, P.R.~China}
\maketitle
\begin{abstract} 
A graph $G$ is $(\varepsilon,p)$-locally dense if $|E(G[U])|\geq \frac{p}{2}|U|^2$ for any set $U\subseteq V(G)$ satisfying $|U|\geq \varepsilon |V(G)|$. The Kohayakawa-Nagle-R\"odl-Schacht (KNRS) conjecture predicts that for every $p, \eta \in (0, 1)$ and every graph $H$, there exists $\varepsilon = \varepsilon(p, \eta, H)$ such that the homomorphism density of $H$ in $G$ is at least $\left(1-\eta\right)\cdot p^{|E(H)|}$ for every $(\varepsilon, p)$-locally dense graph $G$. We study this conjecture by introducing two stronger properties,  weighted-KNRS and KNRS-smoothness. Our main technical result is a negative-moment inequality for rooted weighted homomorphism densities of weighted-KNRS graphs. We use it to derive positive-moment estimates and to establish smoothness and gluing results.

As applications, we prove that every graph whose blocks are cliques or cycles is weighted-KNRS. Every chordal graph in which any two maximal cliques of different orders intersect in at most one vertex is weighted-KNRS. In particular, chordal graphs with clique number at most three are weighted-KNRS. Every generalized theta graph is KNRS. We also prove that gluing cliques onto the edges of an edge-transitive Sidorenko graph produces a KNRS graph. 

The proofs use graphons, the weighted homomorphism inequality, Hölder's Inequality, and moment inequalities.
\end{abstract}
\tableofcontents
\section{Introduction}
Let $G$ and $H$ be graphs. If a mapping $\phi:V(H)\rightarrow V(G)$ satisfies that $\phi(a)\phi(b)\in E(G)$ for each edge $ab\in E(H)$, then we say $\phi$ is a homomorphism from $H$ to $G$. We use ${\rm hom}(H, G)$ to denote the number of homomorphisms from $H$ to $G$. Use
$$t(H,G)=\frac{\operatorname{hom}(H, G)}{|V(G)|^{|V(H)|}}$$ 
to denote the {\it homomorphism density} of $H$ is $G$.
The interplay between randomness and deterministic structure is a central theme in extremal graph theory. A sequence of graphs is called quasirandom if it exhibits random-like behavior in a precise sense. Chung, Graham and Wilson \cite{chung_quasi-random_1989} gave several equivalent characterizations of quasirandom graphs. One of them is stated in the language of homomorphisms: a graph sequence $\{G_n\}$ is $p$-quasirandom if and only if $t(H, G_n)=(p^{|E(H)|}+o(1))$ for any graph $H$. Now let $G$ be a graph of edge density $p$, do we always have ${t}(H,G)\geq p^{|E(H)|}$ for each bipartite graph $H$? Sidorenko\cite{sidorenko_inequalities_1992}, and independently Erd\H{o}s and Simonovits\cite{simonovits_extremal_1984}, addressed this question. It is known as Sidorenko's conjecture.
\begin{conjecture}[Sidorenko's conjecture]\label{conj:Sidorenko}
    For every bipartite graph $H$, there holds 
    \begin{equation}\label{eqt:sidorenko}
        t(H,G) \geq \left(\frac{2|E(G)|}{|V(G)|^2}\right)^{|E(H)|}\quad \text{for every graph $G$}.
    \end{equation}
\end{conjecture}
A bipartite graph $H$ is said to be {\it Sidorenko} if (\ref{eqt:sidorenko}) holds for $H$.
While OpenAI has announced a counterexample to Sidorenko's Conjecture\cite{OAI:A-counterexample-to-Sidorenkos-conjecture-September-23-2026}, the conjecture has nevertheless exerted a profound influence over decades of research in extremal combinatorics. Many graphs are proved to be Sidorenko, including forests\cite{sidorenko_inequalities_1992}, even cycles\cite{sidorenko_inequalities_1992}, complete bipartite graphs\cite{sidorenko_inequalities_1992}, graphs obtained by gluing Sidorenko graphs on a vertex or an edge\cite{li_logarithimic_2011}, bipartite graph with one vertex is joining to all the vertices in the other partite\cite{conlon_approximate_2010}, strong-tree-decomposable graphs\cite{conlon_advances_2018}, weakly norming graphs\cite{hatami_graph_2010}, and graphs obtained by subdividing certain graphs\cite{conlon_advances_2018,im_sidorenkos_2026}. More importantly, new methods and connections are often discovered every time a new class of graphs is verified to be Sidorenko. Results and techniques related to Sidorenko's conjecture are also applied to Tur\'an-type problems\cite{kim_rainbow_2024,janzer_turan_2024,janzer_rainbow_2023,gao_extremal_2023}.

No non-bipartite graph is Sidorenko. To obtain (\ref{eqt:sidorenko}) for a non-bipartite graph $H$, one must restrict $G$. 
\begin{definition}
    Let $\varepsilon,p\in (0,1]$ be constants. A graph $G$ is said to be {\it $(\varepsilon,p)$-locally dense} if for each $U\subseteq V(G)$ with $|U|\geq \varepsilon |V(G)|$, we have
    \[
    |E(G[U])|\geq \frac{p}{2}|U|^2.
    \]
\end{definition}
The family of locally dense graph sequences generalizes the family of quasirandom graph sequences. The locally dense property guarantees the presence of every fixed graph, as well as numerous spanning subgraphs, including powers of Hamiltonian cycles \cite{ebsen_embedding_2020} and spanning subgraphs of bounded bandwidth \cite{staden_bandwidth_2020}. In 2010, Kohayakawa, Nagle, R\"odl, and Schacht \cite{kohayakawa_weak_2010} asked whether the $p$-locally dense condition can guarantee that the homomorphism density of any graph $H$ is lower-bounded (with a small error term) by the expectation of $t(H, G)$ when $G=G(n,p)$. This question is often rephrased as the KNRS conjecture
\begin{conjecture}[KNRS conjecture]
    For every $p, \eta \in (0, 1)$ and every graph $H$, there exists $\varepsilon = \varepsilon(p, \eta, H)$ such that  
     \begin{equation}\label{eqt:KNRS}
        t(H,G) \geq \left(1-\eta\right)\cdot p^{|E(H)|} \quad \text{for every $(\varepsilon, p)$-locally dense graph $G$}.
    \end{equation}
\end{conjecture}
A graph $H$ is said to be {\it KNRS} if (\ref{eqt:KNRS}) holds for $H$. The KNRS property of a clique $K_k$ can be proved by induction on $k$. Reiher \cite {reiher_counting_2014} found a useful inequality for locally dense graphs when proving the KNRS property of odd cycles. Brada\v{c}, Sudakov, and Wigderson \cite{bradac_counting_2024}  recently generalized Reiher's lemma in graphon language (see Lemma~\ref{lem:Reiher}), which they used to find many new KNRS graphs obtained by symmetric gluing operations. 
The KNRS conjecture is closely related to Sidorenko's conjecture. Conlon, Kim, Lee, and Lee \cite{conlon_advances_2018} proved that the 1-subdivision of every KNRS graph is Sidorenko. Subsequent work by Brada\v{c}, Sudakov, and Wigderson \cite{bradac_counting_2024}, Chen, Lin, and Ma \cite{chen_kohayakawa-nagle-rodl-schacht_2024}, Im, Li, and Liu \cite{im_sidorenkos_2026}, and Zhao\cite{zhao2026KNRS} investigated the KNRS and the Sidorenko properties under various subdivision operations. Lee \cite{lee_graph_2021} showed that, alongside Reiher's Lemma, several techniques developed for Sidorenko's conjecture, for instance, the strong-tree-decomposition and entropy method developed in \cite{conlon_advances_2018}, as well as the theory of smoothness \cite{li_logarithimic_2011}, can be adapted to establish the KNRS property for cycles with a chord, unicyclic graphs, and $J$-decomposable graphs when $J$ is a complete multi-partite graph or an odd cycle. Lee \cite{lee_graph_2021} also asked whether every chordal graph is KNRS and whether the graph \tikz[scale=.5, baseline=4pt, every node/.style={circle, draw, fill=black, inner sep=.8pt}]{\draw (0,0) node (a) {} -- (1,0) node (b) {} -- (1,1) node (c) {} -- (0,1) node (d) {} -- cycle; \draw (a) -- (-.5,.5) node {} -- (d); \draw (b) -- (1.5,.5) node {} -- (c);} is KNRS.

Another approach to the KNRS conjecture is to study a weaker version under an additional regularity assumption on the vertex degree. We say an $n$-vertex graph is $(\delta,p)$-nearly regular if all but at most $\delta n$ vertices of $G$ have degree between $(p-\delta)n$ and $(p+\delta)n$.  Brada\v{c}, Sudakov, and Wigderson\cite{bradac_counting_2024} proposed the following conjecture.
\begin{conjecture}[Regular-KNRS conjecture\cite{bradac_counting_2024}]
 For every graph $H$ and any $p,\varepsilon\in (0,1)$, there exists some $\delta>0$ such that $t(H,G)\geq p^{e(H)}-\varepsilon$ for every $(\varepsilon,p)$-locally dense and $(\delta,p)$-nearly regular graph $G$.
\end{conjecture}
Brada\v{c}, Sudakov, and Wigderson\cite{bradac_counting_2024} proved the following:(1) Any graph obtained from a regular-KNRS graph by gluing forests to its vertices is regular-KNRS; (2) Any generalized theta graphs, obtained by joining two fixed vertices with an arbitrary number of internally vertex-disjoint paths of arbitrary lengths, are regular-KNRS. (3) The graph \tikz[scale=.5, baseline=4pt, every node/.style={circle, draw, fill=black, inner sep=.8pt}]{\draw (0,0) node (a) {} -- (1,0) node (b) {} -- (1,1) node (c) {} -- (0,1) node (d) {} -- cycle; \draw (a) -- (-.5,.5) node {} -- (d); \draw (b) -- (1.5,.5) node {} -- (c);} is regular-KNRS. Note that every KNRS graph is regular-KNRS. The converse implication is not known. 

In this paper, we aim to study the KNRS property of the above-mentioned graphs. We define two properties stronger than KNRS: weighted-KNRS and KNRS-smooth on a graphon (see Section \ref{ssec:strong2}). By showing that certain KNRS graphs, including cliques and cycles, are weighted-KNRS and satisfy a suitable smoothness condition, we prove several results on KNRS property and its strengthening.
\begin{theorem}\label{thm:KNRS-add}
The following results hold.
\begin{itemize}
    \item Any graph in which each block is a clique or a cycle is weighted-KNRS, hence KNRS.
    \item Every generalized theta graph obtained by joining two fixed vertices with an arbitrary number of internally vertex-disjoint paths, of arbitrary lengths, is KNRS.
    \item Each chordal graph, in which every two maximal cliques of distinct orders intersect in at most one vertex, is weighted-KNRS. In particular, each chordal graph of clique number at most $3$ is weighted-KNRS.
    \item Graphs obtained by gluing cliques to edges of an edge-transitive Sidorenko graph produce KNRS graphs. In particular, the graph \tikz[scale=.5, baseline=4pt, every node/.style={circle, draw, fill=black, inner sep=.8pt}]{\draw (0,0) node (a) {} -- (1,0) node (b) {} -- (1,1) node (c) {} -- (0,1) node (d) {} -- cycle; \draw (a) -- (-.5,.5) node {} -- (d); \draw (b) -- (1.5,.5) node {} -- (c);} is KNRS.
\end{itemize}   
\end{theorem}
In fact, Powierski\cite{powierski_conjecture_2021} in her unpublished Master Thesis (released in June 2021) has proved the KNRS property of the graph \tikz[scale=.5, baseline=4pt, every node/.style={circle, draw, fill=black, inner sep=.8pt}]{\draw (0,0) node (a) {} -- (1,0) node (b) {} -- (1,1) node (c) {} -- (0,1) node (d) {} -- cycle; \draw (a) -- (-.5,.5) node {} -- (d); \draw (b) -- (1.5,.5) node {} -- (c);} as a corollary of a more general result (see Theorem 6 in \cite{powierski_conjecture_2021}). Our arguments are developed within the KNRS-smoothness framework.  

The rest of the paper is organized as follows. In Section \ref{sec:pre}, we define the so-called ``weighted-KNRS'' and ``KNRS-smooth'' properties, and collect definitions and lemmas needed throughout the paper.
In Section \ref{sec:Weighted-KNRS}, we establish a weighted negative moment result that plays a central role in our treatment for weighted-KNRS graphs. We also show that every vertex-transitive KNRS graph is weighted-KNRS; gluing two weighted-KNRS graphs on a vertex produces a weighted-KNRS graph. Consequently, every graph whose blocks are cliques or cycles are weighted-KNRS, and hence KNRS. In Section \ref{sec:smooth}, we first give an equivalent definition of KNRS-smooth in terms of positive moments, and explain how the KNRS-smooth property facilitates gluing arguments. 
Section \ref{sec:theta} is devoted to the KNRS property of generalized theta graphs. In Section \ref{sec:chordal}, we prove that sub-cliques are KNRS-smooth in cliques, and that $K_k$-decomposable graphs are weighted-KNRS. As a consequence, we show that each chordal graph in which every two maximal cliques of distinct orders intersect in at most one vertex is weighted-KNRS. The four assertions of Theorem \ref{thm:KNRS-add} are proved in Corollaries \ref{cor:clique-cycle-tree}, \ref{cor:theta}, \ref{cor:chordal} and \ref{cor:C4-plus}, respectively.

\section{Preliminaries}\label{sec:pre}
Every graph considered in this work is finite, simple and undirected. Let $G$ be a graph. We use $V(G)$ and $E(G)$ to denote the vertex set and edge set of $G$, and use $e(G)$ to denote the number of edges of $G$. For each $n\in \mathbb{N}$, we use $[n]$ to denote the set $\{i\in \mathbb{N}:1\leq i\leq n\}$.
The logarithmic function $\log(\cdot)$ is the natural logarithm (base $e$). 

\subsection{Graphons}
A {\it graphon} is a measurable function $W:[0,1]^2\rightarrow [0,1]$ satisfying $W(x,y)=W(y,x)$ for all $x,y \in [0,1]$.  A graphon $W$ is said to be {\it $d$-regular} if 
\[
\int_{0}^1 W(x,y) \dd y =d
\]
holds for almost all $x\in [0,1]$.
We write $W\geq \delta$ to say that $W(x,y)\geq \delta$ for all $x,y\in [0,1]$.
For a real $p\in (0,1]$, 
a graphon $W$ is said to be {\it $p$-locally dense} if
\[
\int_{A\times A} W(x,y) \dd x\dd y \geq p|A|^2
\]
for every measurable set $A\subseteq [0,1]$, where $|A|$ is the Lebesgue measure of $A$.
Let $W$ be a graphon and $H$ be a graph. The {\it homomorphism density} of $H$ in $W$, denoted by $t(H,W)$, is defined as
\[
t(H,W):=\int_{[0,1]^{|V(H)|}} \prod_{\{i,j\}\in E(H)}W(x_i,x_j) \prod_{v\in V(H)}\dd x_v.
\]
We set $t(H,W)=1$ when $V(H)=\emptyset$ or $E(H)=\emptyset$.

Sidorenko's conjecture, the KNRS conjecture, and the regular-KNRS conjecture have equivalent statements in the graphon language (see \cite{sidorenko_inequalities_1992} and \cite{bradac_counting_2024}).
\begin{conjecture}[Sidorenko's Conjecture]
 For each bipartite graph $H$ and each graphon $W$, there holds
    $t(H,W)\geq t(K_2,W)^{|E(H)|}$.
\end{conjecture}
\begin{conjecture}[KNRS conjecture]
    For each graph $H$ and each $p$-locally dense graphon $W$, there holds
    $t(H,W)\geq p^{|E(H)|}$.
\end{conjecture}
\begin{conjecture}[Regular-KNRS conjecture]
    For each graph $H$ and each $p$-regular $p$-locally dense graphon $W$, there holds
    $t(H,W)\geq p^{|E(H)|}$.
\end{conjecture}
In this paper, we will work with graphons instead of graphs since the graphon form of the above conjectures is much cleaner than the graph versions.
\subsection{Two stronger properties than KNRS}\label{ssec:strong2}
Let $(x_1,x_2,\ldots,x_n)\in \mathbb{R}^n$ be a vector. For each $\emptyset\neq S=\{v_1,v_2,\ldots,v_s\}\subseteq [n]$ with $v_1< v_2<\ldots <v_s$, we use $x_S$ to denote the vector $(x_{v_1},x_{v_2},\ldots, x_{v_s})$.

Let $W$ be a graphon. Let $H$ be a graph with $V(H)=[n]$ and let $\textbf{f}=(f_1,f_2,\ldots,f_{n})$ be a vector, where each $f_i:[0,1]\rightarrow \mathbb{R}_{\geq 0}$ ($i\in [n]$) is a measurable bounded function. Define
\[
t(H,\textbf{f},W):=\int_{[0,1]^{n}} \prod_{a\in V(H)} f_a(x_a) \cdot \prod_{ab\in E(H)}  W(x_a,x_b) \prod_{a\in V(H)} \dd x_a
\]
to be the {$\bf{f}$-\it weighted homomorphism density} of $H$ in $W$.
For any $S\subset V(H)$ with $|S|\geq 1$ and  any $x_S\in [0,1]^{|S|}$, define
\[
t_S(H,\textbf{f},W;x_S):=\int_{[0,1]^{n-|S|}} \prod_{a\in V(H)\setminus S} f_a(x_a)\cdot \prod_{\{a,b\}\in E(H)\setminus E(H[S])} W(x_a,x_b) \prod_{a\in V(H)\setminus
 S}\dd x_a.
\]
 to be the {\it $S$-rooted $\bf{f}$-weighted homomorphism density} of $H$ in $W$. 
Set $$t_S(H,\textbf{f},W;x_S):=
\begin{cases}
t(H,\textbf{f},W),&\text{if $S=\emptyset$};\cr
1,& \text{if $S=V(H)$}.
\end{cases}
$$
When $S=\{v\}$, we write $t_v(H,\textbf{f},W;x_v)$ instead of $t_{\{v\}}(H,\textbf{f},W;x_{\{v\}})$. When $f_i\equiv 1$ for all $i\in [1,n]$, we write $t_S(H,W;x_S)$ instead of $t_S(H,\textbf{f},W;x_S)$. When $f_i=f$ for all $i\in [n]$, then we write $t_S(H,f,W;x_S)$ instead of $t_S(H,\textbf{f},W;x_S)$.

\begin{definition}[Weighted-KNRS]\label{def:weighted-KNRS}
Let $H$ be a graph with $V(H)=[n]$. We say that $H$ is {\it weighted-KNRS}, if for any nonnegative bounded measurable  function vector $\textbf{f}=(f_1,f_2,\ldots,f_{n})$ and for any $p$-locally dense graphon $W$ with $p\in (0,1]$, there holds
\begin{align}
   t(H,\textbf{f},W)\geq p^{e(H)}\left(\int_0^1 \prod_{i\in V(H)} f_i(x)^{\frac{1}{n}}\dd x\right)^n.
\end{align}
\end{definition}
Obviously, every weighted-KNRS graph is KNRS. Applying the AM-GM Inequality, we can see that $K_2$ is weighted-KNRS. See Sections \ref{sec:Weighted-KNRS} and \ref{sec:chordal} for more weighted-KNRS graphs.

\begin{definition}[KNRS-smooth]\label{def:smooth}
Let $H$ be a graph and $R\subset S \subseteq V(H)$. If $H[R]$ is KNRS, and for any reals $p,\delta \in (0,1]$ and every $p$-locally dense graphon $W\geq \delta$, the following statements hold,
\begin{itemize}
\item[($a$)] $\displaystyle{
\int_{[0,1]^{|R|}}\frac{\prod_{\{i,j\}\in E(H[R])}W(x_i,x_j)}{t(H[R],W)}\log t_{R}(H[S],W;x_R)\prod_{i\in R} \dd x_i \geq  {\left(e(H[S])-e(H[R])\right)}\log p}$;
\item[($b$)]  $\displaystyle{\int_{[0,1]^{|S|}}\frac{\prod_{\{i,j\}\in E(H[S])}W(x_i,x_j)}{t(H[R],W)\cdot t_{R}(H[S],W;x_R)} \log t_S(H,W;x_S)\prod_{j\in S}\dd x_j
\geq {(e(H)-e(H[S]))\log p}}$,
\end{itemize}
then we say that $(H,S,R)$ is {\it KNRS-smooth}. In particular,  
\begin{remark}\label{rm:1}
Recall the definition of $t_S(H,W;x_S)$ for $S\in \{\emptyset,V(H)\}$. We know that
$(H,S,\emptyset)$ is {\it KNRS-smooth} if $H[S]$ is KNRS and
$$\int_{[0,1]^{|S|}}\frac{\prod_{\{i,j\}\in E(H[S])}W(x_i,x_j)}{t(H[S],W)} \log t_S(H,W;x_S)\prod_{j\in S}\dd x_j
\geq {(e(H)-e(H[S]))\log p};$$  
$(H,V(H),\emptyset)$ is {\it KNRS-smooth} if and only if $H$ is KNRS.
\end{remark}
\end{definition}
In Section \ref{sec:smooth}, we give an equivalent definition of KNRS-smooth in positive moment form. The following proposition shows that KNRS-smoothness implies the KNRS property.
\begin{lemma}\label{lem:smooth2KNRS}
Let $H$ be a graph. If $(H,S,R)$ is KNRS-smooth for $R\subset S\subseteq V(H)$, then $H$ is KNRS.
\end{lemma}
\begin{proof}
Let $W$ be a $p$-locally dense graphon. For each $\delta\in (0,1]$ and any $x,y\in [0,1]$, define 
\[
W_\delta(x,y):=\max\{W(x,y),\delta\}
\]
Then $W_\delta$ is also a $p$-locally dense graphon. Set $F:=H[S]$. Let $X_S=(X_R,X_{S\setminus R})$ be a random vector on $[0,1]^{|R|}\times [0,1]^{|S|-|R|}$ with probability density  on $x_S$ being 
$$\frac{\prod_{\{i,j\}\in E(F)}W_\delta(x_i,x_j)}{t(H[R],W_\delta)\cdot t_R(F,W_\delta;x_R)}.$$
We will prove that $\log t(H, W_\delta)\geq e(H)\log p$.

First, assume that $R\neq \emptyset$. Then the marginal distribution of $X_R$ has probability density $\frac{\prod_{\{i,j\}\in E(H[R])}W_\delta(x_i,x_j)}{t(H[R],W_\delta)}$ on $x_R$. 
According to the definition of KNRS-smoothness, we have $$t(H[R],W_\delta)\geq p^{e(H[R])}, $$
\begin{align*}
\mathbb{E}_{X_R}\log t_{R}(F,W_\delta;X_R)=&\int_{[0,1]^{|R|}} \frac{\prod_{\{i,j\}\in E(H[R])}W_\delta(x_i,x_j)}{t(H[R],W_\delta)}\log t_{R}(F,W_\delta;X_R)\prod_{i\in R} \dd x_i \\
\geq &(e(F)-e(H[R]))\log p
\end{align*}
and
\begin{align*}
\mathbb{E}_{X_S} \log t_S(H,W_\delta;X_S)
=&\int_{[0,1]^{|S|}}\frac{\prod_{\{i,j\}\in E(H[S])}W_\delta(x_i,x_j)}{t(H[R],W_\delta)\cdot t_{R}(H[S],W_\delta;x_R)} \log t_S(H,W_\delta;x_S)\prod_{j\in S}\dd x_j\\
\geq &{(e(H)-e(F))\log p}.
\end{align*}
Applying Jensen's Inequality to the function $\log(\cdot)$, we get
\begin{align*}
&\log t(H,W_\delta)\\
=&\log \int_{[0,1]^{|S|}} t(H[R],W_\delta)\cdot t_R(F,W_\delta;x_R)\cdot \frac{\prod_{\{i,j\}\in E(F)}W_\delta(x_i,x_j)}{t(H[R],W_\delta)\cdot t_R(F,W_\delta;x_R)}\cdot t_S(H,W_\delta;x_S)\prod_{i\in S} \dd x_i\\
=&\log\left[\mathbb{E}_{X_R}\left(t_R(F,W_\delta;X_R)\cdot \mathbb{E}_{X_{S\setminus R}|X_R}t_S(H,W_\delta;X_S)\right)\right]+\log t(H[R],W_\delta)\\
\geq &\mathbb{E}_{X_R} \log t_R(F,W_\delta;X_R)+\mathbb{E}_{X_R} \log\mathbb{E}_{X_{S\setminus R}|X_R}t_S(H,W_\delta;X_S)+\log t(H[R],W_\delta)\\
\geq& \mathbb{E}_{X_R} \log t_R(F,W_\delta;X_R)+\mathbb{E}_{X_R}\mathbb{E}_{X_{S\setminus R}|X_R}\log t_S(H,W_\delta;X_S)+\log t(H[R],W_\delta)\\
=&\mathbb{E}_{X_R} \log t_R(F,W_\delta;X_R)+\mathbb{E}_{X_S}\log t_S(H,W_\delta;X_S)+\log t(H[R],W_\delta)\geq e(H)\log p.
\end{align*}
Now assume that $R=\emptyset$. According to the definition, if $(H,S,\emptyset)$ is KNRS-smooth, then $S$ is KNRS, namely $t(F,W_\delta)\geq p^{e(F)}$, and 
\begin{align*}
    \mathbb{E}_{X_S} \log t_S(H,W;x_S)=&\int_{[0,1]^{|S|}}\frac{\prod_{\{i,j\}\in E(F)}W(x_i,x_j)}{t(F,W)} \log t_S(H,W;x_S)\prod_{j\in S}\dd x_j\\
\geq& {(e(H)-e(F))\log p}.
\end{align*}
We get
\begin{align*}
&\log t(H,W_\delta)\\
=&\log \int_{[0,1]^{|S|}} t(F,W_\delta)\cdot \frac{\prod_{\{i,j\}\in E(F)}W_\delta(x_i,x_j)}{t(F,W_\delta)}\cdot t_S(H,W_\delta;x_S)\prod_{i\in S} \dd x_i\\
=&\log\left(\mathbb{E}_{X_S}t_S(H,W_\delta;X_S)\right)+\log t(F,W_\delta)\\
\geq &~\mathbb{E}_{X_S}\log t_S(H,W_\delta;X_S)+\log t(F,W_\delta)\geq e(H)\log p.
\end{align*}
Note that for every $\delta \in (0,1]$, 
\begin{align*}
    t(H,W_\delta)\leq  \int_{[0,1]^{|V(H)|}}\prod_{ab\in E(H)}  (W(x_a,x_b)+\delta) \prod_{a\in V(H)} \dd x_a\leq t(H,W)+e(H)\cdot\delta\cdot(1+\delta)^{e(H)-1}.
\end{align*}
We get
\begin{align*}
t(H,W)\geq\lim_{\delta\rightarrow0^+} \left(t(H,W_\delta)-e(H)\cdot\delta\cdot(1+\delta)^{e(H)-1}\right)\geq p^{e(H)}.
\end{align*}
This completes the proof.
\end{proof}
\subsection{Tools and lemmas}
Reiher\cite{reiher_counting_2014} gives a frequently used Lemma on locally dense graphs. 
\begin{lemma}
    Let $G$ be a $(\varepsilon,p)$-locally dense graph on $n$ vertices. Let $f:V(G)\rightarrow [0,1]$ be a function satisfying $\sum_{x\in V(G)} f(x)\geq \varepsilon n$, we have
    \[
    \sum_{xy\in E(G)} f(x)f(y)\geq \frac{p}{2}\cdot \left(\sum_{x\in V(G)}f(x)\right)^2-n.
    \]
\end{lemma}

Bradač, Sudakov, and Wigderson \cite{bradac_counting_2024} developed a graphon version of Reiher's Lemma, yielding an equivalent characterization of locally dense graphons.
\begin{lemma}[Bradač-Sudakov-Wigderson \cite{bradac_counting_2024}]\label{lem:Reiher}
Let $W$ be a graphon. Then $W$ is $p$-locally dense if and only if for every bounded measurable function $f:[0,1]\rightarrow [0,\infty)$, we have
\[\int_{0}^1 f(x)W(x,y)f(y) \dd x\dd y\geq p \left(\int_{[0,1]} f(x)\dd x\right)^2.\]
\end{lemma}
Bradač-Sudakov-Wigderson also extended this Lemma to arbitrary KNRS graphs.
\begin{lemma}[Bradač-Sudakov-Wigderson \cite{bradac_counting_2024}]\label{lem:vertex-key}
    Let $W$ be a $p$-locally dense graphon and let $f:[0,1]\rightarrow[0,\infty)$ be a bounded measurable function. If $H$ is a KNRS graph, then
    $$\int_{{[0,1]}^{|V(H)|}} \prod_{v\in V(H)}f(x_v) \prod_{uv\in E(H)} W(x_u,x_v) \prod_{v\in V(H)} \dd x_v \geq p^{e(H)}\left(\int_{[0,1]} f(x)\dd x\right)^{|V(H)|}.$$
\end{lemma}
H\"older's Inequality is powerful for homomorphism counting problems (see \cite{sidorenko_inequalities_1992,sidorenko_correlation_1993, conlon_sidorenkos_2021}).
\begin{lemma}[H\"{o}lder's Inequality]\label{lem:Holder}
    Let $p_1, \ldots, p_k, r \in \mathbb{R}^+$ satisfies that $\frac{1}{p_1} + \ldots + \frac{1}{p_k} = \frac{1}{r}$. For any measurable functions $f_1, \ldots, f_k:[0, 1] \rightarrow \mathbb{R}$, there holds 
     $$\prod_{i=1}^k \left(\int_{[0, 1]}|f_i|^{p_i} \mathrm{d}x\right)^{1/p_i} \geq \left(\int_{[0, 1]} \left(\prod_{i=1}^k |f_i| \right)^{r}\mathrm{d}x\right)^{1/r}.$$
\end{lemma}
It is known that the disjoint union of two Sidorenko/KNRS graphs must be Sidorenko/KNRS. In the following we show that the similar result holds for weight-KNRS property.
\begin{lemma}\label{lem:disjoint}
Let $H_1$ and $H_2$ be weighted-KNRS graphs. Let $H$ be the  disjoint union of $H_1$ and $H_2$. Then $H$ is weighted-KNRS.  
\end{lemma}
\begin{proof}
Assume $V(H_1)=\{1,2,\ldots,n_1\}$ and $V(H_1)=\{n_1+1,n_1+2,\ldots,n_1+n_2\}$. 
Let $W$ be a $p$-locally dense graphon and let $\textbf{f}=(f_1,f_2,\ldots,f_{n_1+n_2})$ be a vector of bounded measurable non-negative functions. Since $H_1$ and $H_2$ are weighted-KNRS, we have
\begin{align*}
    t(H,\textbf{f},W)=&t(H_1,\textbf{f}|_{V(H_1)},W)\cdot t(H_2,\textbf{f}|_{V(H_2)},W)\\
    \geq & ~p^{e(H_1)+e(H_2)}\left(\int_0^1 \prod_{i=1}^{n_1} f_i(x)^{\frac{1}{n_1}}\dd x\right)^{n_1}\cdot  \left(\int_0^1 \prod_{i=n_1+1}^{n_1+n_2} f_i(x)^{\frac{1}{n_2}}\dd x\right)^{n_2}\\
    \geq & ~p^{e(H_1)+e(H_2)}\left(\int_0^1 \prod_{i=1}^{n_1+n_2} f_i(x)^{\frac{1}{n_1+n_2}}\dd x\right)^{n_1+n_2}.
\end{align*}
The last line is attained by H\"older's Inequality.
\end{proof}
The following lemma allows us to assume, when verifying the KNRS or weighted-KNRS properties, that the locally dense graphon $W$ and the functions in a function vector $\textbf{f}$ are bounded below by a positive constant.
\begin{lemma}\label{lem:delta}
    Let $H$ be a graph with $V(H)=[n]$. Let $W$ be a $p$-locally dense graphon, and let ${\bf f}=(f_1,f_2,\ldots,f_n)$ be a vector of measurable, bounded, non-negative functions. For a constant $\delta>0$, define 
    $W_\delta(x,y)=\max\{W(x,y),\delta\}\quad \text{and} \quad {\bf f}_\delta=(f_1+\delta, f_2+\delta,\ldots,f_n+\delta).$
    If $$\displaystyle{ t(H,{\bf f}_\delta,W_\delta)\geq p^{e(H)}\left(\int_0^1 \prod_{i=1}^n f_i(x)^{\frac{1}{n}}\dd x\right)^n}$$ for every $\delta\in (0,1)$, then $$\displaystyle{ t(H,{\bf f},W)\geq p^{e(H)}\left(\int_0^1 \prod_{i=1}^n f_i(x)^{\frac{1}{n}}\dd x\right)^n}.$$
\end{lemma}
\begin{proof}
Note that $W_\delta$ is a $p$-locally dense graphon and $\textbf{f}_\delta$ is bounded. Without loss of generality, assume that $\|f_i\|_\infty\leq 1$ for all $i\in [n]$.
We have
\begin{align*}
    t(H,{\bf f}_\delta,W_\delta)\leq & \int_{[0,1]^{n}} \prod_{i\in V(H)} (f_i(x_i)+\delta) \cdot \prod_{ab\in E(H)} \max\{W(x_a,x_b),\delta\} \prod_{v\in V(H)} \dd x_v\\
    \leq& n\delta(1+\delta)^{n-1}+\int_{[0,1]^{n}} \prod_{i\in V(H)} f_i(x_i)\cdot \prod_{ab\in E(H)}  (W(x_a,x_b)+\delta) \prod_{v\in V(H)} \dd x_v\\
    \leq&~t(H,{\bf f},W)+e(H)\cdot\delta\cdot(1+\delta)^{e(H)-1}+n\delta(1+\delta)^{n-1}.
\end{align*}
Therefore
\begin{align*}
    t(H,\textbf{f},W)\geq&\lim_{\delta\rightarrow0^+} \left(t(H,\textbf{f}_\delta,W_\delta)-e(H)\cdot\delta\cdot(1+\delta)^{e(H)-1}-n\delta(1+\delta)^{n-1}\right)\\
    \geq & ~p^{e(H)}\left(\int_0^1 \prod_{i\in V(H)} f_i(x)^{\frac{1}{n}} \dd x\right)^{n}.
\end{align*}
This completes the proof.    
\end{proof}
\section{Weighted-KNRS property}\label{sec:Weighted-KNRS}
In this section, we establish several results related to the weighted-KNRS property. The first is a negative moment result (Lemma \ref{lem:vertex-key-negative}), which is frequently used together with H\"older's Inequality in this paper and is also related to the KNRS-smooth property (see Lemma \ref{lem:NM-LOG}). The second and third results aim to identify which graphs are weighted-KNRS by showing that each vertex-transitive KNRS graph is weighted-KNRS, and gluing two weighted-KNRS graphs on a vertex produces a weighted-KNRS graph. As a corollary, we show that any graph with each block being a cycle or a clique is weighted-KNRS. This generalizes a result of Lee \cite{lee_graph_2021} that each unicyclic graph is KNRS.
\subsection{A key Lemma}
\begin{lemma}\label{lem:vertex-key-negative}
Let $H$ be a weighted-KNRS graph with $V(H)=[n]$ and $|E(H)|\geq 1$. Let $v$ be a vertex of $H$. Then for every $p$-locally dense graphon $W$ and for any bounded non-negative measurable function vector ${\bf{f}}=(f_1,f_2,\ldots,f_n)$, we have
\begin{align}\label{eq:fNM}
    \int_{\{x:~t_{v}(H,{\bf{f}},W;x)>0\}} \left(\frac{\prod_{i\in V(H)\setminus\
    \{v\}} f_i(x)}{t_{v}(H,{\bf f},W;x)}\right)^{\frac{1}{n-1}}\dd x\leq \left(\frac{1}{p}\right)^{\frac{e(H)}{n-1}}.
\end{align}
Moreover, 
\begin{equation}
\int_{\{x:~t_{v}(H,{\bf{f}},W;x)>0\}} \prod_{i\in V(H)\setminus \{v\}}f_i(x)^{\frac{1}{n-1}}\dd x =\int_0^1 \prod_{i\in V(H)\setminus \{v\}}f_i(x)^{\frac{1}{n-1}}\dd x.    
\end{equation}
\end{lemma}
\begin{proof}
We may assume that $\| f_i \|_{\infty}\leq 1$ for all $i\in [n]$.
Set $$A:=\{x:t_{v}(H,{\bf{f}},W;x)>0\} \quad \text{and} \quad 
A_k:=\{x:t_{v}(H,{\bf{f}},W;x)\geq \frac{1}{k}\} \quad\text{for $k\in \mathbb{N}^+$}.
$$
For each $j\in \mathbb{N}^+$, define $W_j:[0,1]^2\rightarrow [0,1]$ and a function vector $\textbf{f}_j$ with
\[
W_{j}(x,y):=\max\{W(x,y),\frac{1}{j}\}
\quad \text{and} \quad {\bf{f}}_j:=(f_1+\frac{1}{j},f_2+\frac{1}{j},\ldots,f_n+\frac{1}{j}).\]
Then $W_j$ is a $p$-locally dense graphon with $W_j(x,y)\geq \frac{1}{j}$ for all $x,y\in [0,1]$, and ${\bf{f}}_j$ is bounded and positive. Thus the function $t_{v}(H,{\bf{f}}_j,W_j;x)^{-1}$ admits a constant upper bound
since
\begin{align*}
t_{v}(H,{\bf{f}}_j,W_j;x)&= \int_{{[0,1]}^{|V(H)|-1}}\prod_{a\in V(H)\setminus\{v\}}\left(f_a(x_a)+\frac{1}{j}\right)\prod_{st\in E(H)}  W_j(x_s,x_t)\prod_{i\in V(H)\setminus\{v\}} \dd x_i\\
&\geq \left(\frac{1}{j}\right)^{e(H)+n-1}.
\end{align*}
Define for all $x\in [0,1]$ and $y\in A$ that
$$F_j(x):=\left(\frac{\prod_{i\in V(H)\setminus\{v\}} \left(f_i(x)+\frac{1}{j}\right)}{t_{v}(H,{\bf{f}}_j,W_j;x)}\right)^{\frac{1}{n-1}}$$
and
$$F(y):=\left(\frac{\prod_{i\in V(H)\setminus\{v\}} f_i(y)}{t_{v}(H,{\bf{f}},W;y)}\right)^{\frac{1}{n-1}}.$$
Define ${\bf g}=(g_1,g_2,\ldots,g_n)$ with 
\[
g_i(x)=\begin{cases}
     f_i(x)+\frac{1}{j}, &\text{if $i\in [n]\setminus \{v\}$},\cr
    \displaystyle{\left(\frac{\prod_{i\in V(H)\setminus\
    \{v\}} (f_i(x)+\frac{1}{j})}{t_{v}(H,{\bf{f}}_j,W_j;x)^n}\right)^{\frac{1}{n-1}}},& \text{if $i=v$},
\end{cases}
\] 
for all $x\in [0,1]$. Then $g_i$ is a measurable and bounded non-negative function for all $i\in [n]$,  and 
\[
 \prod_{i\in V(H)} g_i^{\frac{1}{n}}(x)=
     \left(\frac{\prod_{i\in V(H)\setminus\{v\}} \left(f_i(x)+\frac{1}{j}\right)}{t_{v}(H,{\bf{f}}_j,W_j;x)}\right)^{\frac{1}{n-1}}=F_j(x).
\]
Since $H$ is weighted-KNRS, we have
\begin{align*}
t(H,\textbf{g},W_j)\geq p^{e(H)}\cdot \left(\int_0^1 \prod_{i\in V(H)} g_i^{\frac{1}{n}}(x)\dd x\right)^{n}=p^{e(H)}\cdot \left(\int_0^1 F_j(x)\dd x\right)^n.
\end{align*}
Note that
\[
t(H,\textbf{g},W_j)=\int_{0}^1 g_v(x)t_{v}(H,\textbf{g},W_j;x)\dd x=\int_{0}^1 g_v(x)t_{v}(H,\textbf{f}_j,W_j;x)\dd x=\int_0^1 F_j(x)\dd x.
\]
We have
\[
\int_0^1 F_j(x)\dd x\leq \left(\frac{1}{p}\right)^\frac{e(H)}{n-1}.
\]
Therefore
\begin{align*}\label{eq:NM}
 \int_{A_k} F_j(x) \dd x\leq \int_0^1 F_j(x)\dd x\leq \left(\frac{1}{p}\right)^\frac{e(H)}{n-1}.  
\end{align*}

Recall that for each $x\in A_k$,
$$
F_j(x)\leq \left(\frac{\prod_{i\in V(H)\setminus\{v\}} (f_i(x)+1)}{t_{v}(H,{\bf{f}},W;x)}\right)^{\frac{1}{n-1}}\leq 2{k}^{\frac{1}{n-1}}~~\text{for all $j\in \mathbb{N}^+$}.
$$
and for every $x\in A_k$, we have
\[
\lim_{j\rightarrow +\infty} F_j(x)=F(x),
\] 
By the dominated convergence theorem, we get
\begin{align*}
    \int_{A_k} F(x) \dd x=&\lim_{j\rightarrow +\infty} \int_{A_k} F_j(x) \dd x
    \leq \left(\frac{1}{p}\right)^{\frac{e(H)}{n-1}}
\end{align*}
Note that 
$\int_{A_k} F(x) \dd x\leq \int_{A_{k+1}} F(x) \dd x$ for all $k\in \mathbb{N^+}$. By the monotone convergence theorem, we obtain
\[
\int_A F(x)\dd x=\lim_{k\rightarrow +\infty} \int_{A_k} F(x)\dd x \leq \left(\frac{1}{p}\right)^{\frac{e(H)}{n-1}}.
\]
This completes the proof of (\ref{eq:fNM}). 
Set
$$\Gamma: =\int_0^1 \prod_{i\in V(H)\setminus \{v\}}f_i(x)^{\frac{1}{n-1}}\dd x.$$
If $\Gamma=0$, then $$0\leq \int_{A} \prod_{i\in V(H)\setminus \{v\}}f_i(x)^{\frac{1}{n-1}}\dd x \leq \Gamma=0.$$
Now assume that $\Gamma>0$. 
Set $\bar{A}:=[0,1]\setminus A$. It is sufficient to prove that
$$\int_{\bar{A}} \prod_{i\in V(H)\setminus\{v\}}f_i(x)^{\frac{1}{n-1}}\dd x=0.$$

We first see that $t_{v}(H,{\bf{f}},W_j;x)$ is lower-bounded by a positive constant since   
\begin{align*}
t_{v}(H,{\bf{f}},W_j;x)&= \int_{{[0,1]}^{|V(H)|-1}}\prod_{a\in V(H)\setminus\{v\}}f_a(x_a) \prod_{st\in E(H)}  W_j(x_s,x_t)\prod_{a\in V(H)\setminus\{v\}} \dd x_a\\
&\geq  \int_{{[0,1]}^{|V(H)|-1}}\left(\frac{1}{j}\right)^{e(H)}\prod_{a\in V(H)\setminus\{v\}}f_a(x_a) \prod_{a\in V(H)\setminus\{v\}} \dd x_a\\
&\geq \left(\frac{1}{j}\right)^{e(H)}\cdot\left(\int_{{[0,1]}}\prod_{a\in V(H)\setminus \{v\}}f_a(x)^{\frac{1}{n-1}}\dd x\right)^{n-1}=\left(\frac{1}{j}\right)^{e(H)}\cdot \Gamma^{n-1}.
\end{align*}
The last line is obtained by H\"older's Inequality.
Since $W_j$ is a $p$-locally dense graphon, by (\ref{eq:fNM}), we get
\begin{equation}\label{eq:Wjleq}
    \int_{0}^1\left(\frac{\prod_{i\in V(H)\setminus\{v\}} f_i(x)}{t_{v}(H,\textbf{f},W_j;x)}\right)^{\frac{1}{n-1}}\dd x 
    \leq \left(\frac{1}{p}\right)^{\frac{e(H)}{n-1}}
\end{equation}

Recall the assumption that $\lVert f_i \rVert_{\infty}\leq 1$ for all $i\in [n]$. We get
\begin{align*}
&t_{v}(H,\textbf{f},W_j;x_v)-t_{v}(H,\textbf{f},W;x_v)\\
=& \int_{[0,1]^{n-1}} \prod_{a\in V(H)\setminus\{v\}}f_a(x_a) \prod_{st\in E(H)}  W_j(x_s,x_t)\prod_{i\in V(H)\setminus\{v\}} \dd x_i-t_{v}(H,\textbf{f},W;x_v)\\
\leq&\int_{[0,1]^{n-1}} \prod_{a\in V(H)\setminus\{v\}}f_a(x_a)\prod_{st\in E(H)}  (W(x_s,x_t)+\frac{1}{j})\prod_{i\in V(H)\setminus\{v\}} \dd x_i-t_{v}(H,\textbf{f},W;x_v)\\
\leq&  \frac{e(H)}{j}\left(1+\frac{1}{j}\right)^{e(H)-1}\triangleq \Delta_j.
\end{align*}
Thus 
\[
\Delta_j>0,~~\text{and}~~\lim_{j\rightarrow +\infty} \Delta_j=0.
\]
In particular,
$t_{v}(H,\textbf{f},W_j;x)\leq \Delta_j$ for all $x\in \bar A$.

Suppose to the contrary that $$\int_{\bar A} \prod_{i\in V(H)\setminus\{v\}}f^{\frac{1}{n-1}}_i(x)\dd x=\varepsilon>0.$$ Then
\begin{align*}
 \lim_{j\rightarrow +\infty}\int_{\bar A} \left(\frac{\prod_{i\in V(H)\setminus\{v\}}f_i(x)}{t_{v}(H,\textbf{f},W_j;x)}\right)^{\frac{1}{n-1}}\dd x  
 \geq  \lim_{j\rightarrow +\infty}\int_{\bar A} \frac{\prod_{i\in V(H)\setminus\{v\}}f_i(x)^{\frac{1}{n-1}}}{\Delta_j^{\frac{1}{n-1}}}\dd x
 = \lim_{j\rightarrow +\infty}\frac{\varepsilon}{\Delta_j^{\frac{1}{n-1}}}=+\infty.
\end{align*}
From (\ref{eq:Wjleq}), a contradiction occurs since
\begin{align*}
    \lim_{j\rightarrow +\infty}\int_{\bar A} \left(\frac{\prod_{i\in V(H)\setminus\{v\}}f_i(x)}{t_{v}(H,\textbf{f},W_j;x)}\right)^{\frac{1}{n-1}}\dd x &\leq  \lim_{j\rightarrow +\infty}\int_{0}^1\left(\frac{\prod_{i\in V(H)\setminus\{v\}} f_i(x)}{t_{v}(H,\textbf{f},W_j;x)}\right)^{\frac{1}{n-1}}\dd x
    &\leq \left(\frac{1}{p}\right)^{\frac{e(H)}{n-1}}.
\end{align*}
The proof is complete.
\end{proof}

\subsection{Vertex-transitive KNRS graphs are weighted-KNRS}
It is not hard to see that every clique is weighted-KNRS by applying the AM-GM Inequality. Such a simple observation also applies to every vertex-transitive KNRS graph.
\begin{theorem}\label{thm:v-transitive}
Each vertex-transitive KNRS graph is weighted-KNRS. In particular, cliques and cycles are weighted-KNRS.
\end{theorem}
\begin{proof}
    Let $H$ be a vertex-transitive graph with the KNRS property. Assume that $V(H)=[n]$ and $\Phi$ is the automorphism group of $H$. Let $W$ be a $p$-locally dense graphon. For a bounded function vector $\textbf{f}=(f_1,f_2,\ldots,f_n)$ and any $\phi\in \Phi$, we have
    \[
t(H,\textbf{f},W):=\int_{[0,1]^n} \prod_{a\in V(H)} f_a(x_{\phi(a)}) \cdot \prod_{st\in E(H)}  W(x_s,x_t) \prod_{i\in V(H)} \dd x_i.
    \]
Since $H$ is vertex-transitive, the number of automorphisms sending a vertex $a$ to a vertex $b$ is $|\Phi|/n$, which is independent of $a$ and $b$. Set $$g(x):=\prod_{a\in V(H)}f^{\frac{1}{n}}_a(x).$$ Then by the AM-GM Inequality, 
\begin{align*}
t(H,\textbf{f},W)=&\int_{[0,1]^n} {\frac{1}{|\Phi|}}\sum_{\phi\in \Phi}\left(\prod_{a\in V(H)}f_a(x_{\phi(a)}) \cdot \prod_{st\in E(H)}  W(x_s,x_t)\right)\prod_{i\in V(H)} \dd x_i\\
\geq & \left(\int_{[0,1]^n} \prod_{a\in V(H)} \prod_{\phi\in \Phi}f_a(x_{\phi(a)}) ^{\frac{1}{|\Phi|}}\cdot \prod_{st\in E(H)}  W(x_s,x_t) \prod_{i\in V(H)} \dd x_i\right)\\
\geq & \left(\int_{[0,1]^n} \prod_{a\in V(H)} \prod_{b\in V(H)}f^{\frac{1}{n}}_a(x_{b}) \cdot \prod_{st\in E(H)}  W(x_s,x_t) \prod_{i\in V(H)} \dd x_i\right)\\
=&\left(\int_{[0,1]^n} \prod_{b\in V(H)}g(x_{b}) \cdot \prod_{st\in E(H)}  W(x_s,x_t) \prod_{i\in V(H)} \dd x_i\right)\\
\geq & ~p^{e(H)}\cdot \left(\int_0^1 g(x)\dd x\right)^n.
\end{align*}
The last line holds by Lemma \ref{lem:vertex-key} since $H$ is KNRS. 
The proof is complete.
\end{proof}
\subsection{Gluing on a vertex keeps weighted-KNRS}
It is proved in \cite{bradac_counting_2024} that any graph obtained by gluing forests to the vertices of a regular-KNRS graph is regular-KNRS. In general, it is not even clear whether gluing a pendant vertex to a KNRS graph produces a KNRS graph. Taking advantage of the setting of the vector function $\textbf{f}$, where all the functions are independent, we show that gluing two weighted-KNRS graphs on a vertex produces weighted-KNRS graphs.
\begin{theorem}\label{thm:glue-v}
    If graphs $H_1$ and $H_2$ are weighted-KNRS, then any graph obtained by gluing $H_1$ to $H_2$ on a vertex is weighted-KNRS.
\end{theorem}
\begin{proof}
Let $H$ be a graph with $V(H)=S_1\cup S_2$, where $S_1\cap S_2=\{v\}$, $H[S_1]\cong H_1$, $H[S_2]\cong H_2$ and $E(H)=E(H_1)\cup E(H_2)$. We need to prove that $H$ is weighted-KNRS. Let $W$ be a $p$-locally dense graphon and let $\textbf{f}=(f_1,f_2,\ldots,f_n)$ be a bounded function vector. According to Lemma \ref{lem:delta}, we may further assume that $W, f_1,f_2,\ldots,f_n$ are lower-bounded by a positive constant $\delta$.
Set 
\[
Q_1:=\int_0^1 t_{v}(H_2,\textbf{f}|_{S_2},W;x)^{\frac{1}{|S_1|}}\cdot \prod_{a\in S_1} f_a(x)^{\frac{1}{|S_1|}}\dd x
\]
and
\[
Q_2:=\int_{0}^1 \left(\frac{\prod_{a\in S_2\setminus\
    \{v\}} f_a(x)}{t_{v}(H_2,\textbf{f}|_{S_2},W;x)}\right)^{\frac{1}{|S_2|-1}}\dd x
\]

Apply Lemma \ref{lem:vertex-key-negative} to $H_2$, $\textbf{f}|_{S_2}$ and $v$, we get
\begin{align*}\label{eq:1geq}
    Q_2\leq \left(\frac{1}{p}\right)^{\frac{e(H_2)}{|S_2|-1}}.
\end{align*}
Equivalently,
\begin{align}
    1\geq p^{e(H_2)}Q_2^{|S_2|-1} .
\end{align}

Since $H_1$ is weighted-KNRS, we have
    \begin{align*}
 t(H,\textbf{f},W)& =\int_0^1 t_{v}(H_1,\textbf{f}|_{S_1},W;x_v)\cdot t_{v}(H_2,\textbf{f}|_{S_2},W;x_v) \cdot f_v(x_v)\dd x_v\\   
&=\int_{[0,1]^{|S_1|}} t_{v}(H_2,\textbf{f}|_{S_2},W;x_v) \cdot f_v(x_v)\cdot \prod_{a\in S_1\setminus\{v\}} f_a(x_a) \cdot \prod_{st\in E(H[S_1])}  W(x_s,x_t) \prod_{a\in S_1} \dd x_a\\
&\geq p^{e(H_1)} \left(\int_0^1 \left(t_{v}(H_2,\textbf{f}|_{S_2},W;x) \cdot f_v(x)\right)^{\frac{1}{|S_1|}}\cdot \prod_{a\in S_1\setminus\{v\}} f^{\frac{1}{|S_1|}}_a(x)\dd x\right)^{|S_1|}\\
&= p^{e(H_1)} Q_1^{|S_1|}.
    \end{align*}

By (\ref{eq:1geq}) and H\"{o}lder's Inequality, we get
\begin{align*}
t(H,\textbf{f},W)
& \geq p^{e(H_1)+e(H_2)}\left(Q_1^{\frac{|S_1|}{|S_1|+|S_2|-1}}\cdot Q_2^{\frac{|S_2|-1}{|S_1|+|S_2|-1}}\right)^{|S_1|+|S_2|-1}\\
&\geq p^{e(H_1)+e(H_2)}\left(\int_0^1 \prod_{a\in S_1} f_a(x)^{\frac{1}{|V(H)|}}\cdot \prod_{a\in S_2\setminus\
    \{v\}} f_a(x)^{\frac{1}{|V(H)|}} \dd x\right)^{|V(H)|}\\
    &=p^{e(H)}\left(\int_0^1 \prod_{a\in V(H)} f_a(x)^{\frac{1}{|V(H)|}} \dd x\right)^{|V(H)|}.
\end{align*}
This completes the proof. 
\end{proof}
Since cliques and cycles are weighted-KNRS, the following result holds directly by Theorem \ref{thm:glue-v}.
\begin{cor}\label{cor:clique-cycle-tree}
    Any graph, in which each block is either a clique or a cycle, is weighted-KNRS, hence KNRS.
\end{cor}
\section{KNRS-smoothness}\label{sec:smooth}
The notion of smoothness originates in \cite{li_logarithimic_2011}, 
which enables one to obtain Sidorenko graphs by gluing two Sidorenko graphs on a common smooth subgraph. Lee \cite {lee_graph_2021} gave a more general definition of smoothness, which was used to prove the KNRS property of unicyclic graphs. The smooth method is very close to the entropy method, where finding a nice distribution on the items to be counted is crucial. In this section, we use positive moments to give an equivalent form of Definition \ref{def:smooth}, which facilitates applying Lemma \ref{lem:vertex-key-negative} and H\"older's Inequality.
\subsection{An equivalent definition of KNRS-smoothness}
The following lemma relates negative moments, positive moments, and the logarithmic expectation of a positive random variable.
\begin{lemma}\label{lem:NM-LOG}
    Let $X$ be a bounded positive random variable on a probability space. Let $c>0$ be a constant. The following statements hold.
\\
$(i)$ If there exists $\beta>0$ such that $\mathbb{E}(X^{-\beta})\leq c^{-\beta}$, then $\mathbb{E} (X^{\alpha})\geq c^{\alpha}$ for any $\alpha>0$.\\
$(ii)$ $\mathbb{E}\log X\geq \log c$ if and only if  $\mathbb{E}(X^\alpha)\geq c^\alpha$ for any $\alpha>0$.
\end{lemma}
\begin{proof}
  ($i$) Given any $\beta>0$ and $\alpha>0$, by Jensen's Inequality, we get 
  \begin{align*}
       \mathbb{E}(X^{\alpha})=\mathbb{E}\left[(X^{-\beta})^\frac{-\alpha}{\beta}\right] &\geq 
       (\mathbb{E} X^{-\beta})^\frac{-\alpha}{\beta}
       \geq( c^{-\beta})^\frac{-\alpha}{\beta}=c^\alpha. 
  \end{align*}
  ($ii$) Assume that $\mathbb{E}\log X\geq \log c$. For any $\alpha>0$, by Jensen's Inequality, we have
  \begin{align*}
      \log \mathbb{E}(X^\alpha)\geq \alpha\cdot \mathbb{E}\log X \geq \alpha \log c.
  \end{align*}
  Hence $\mathbb{E}(X^\alpha)\geq c^{\alpha}$. 
  Now we prove the other direction.
  Set $$
h_\alpha(X):=\frac{1-X^{\alpha}}{\alpha} \quad\text{for $\alpha \in (0,1]$}.$$
By the convexity of the exponential function, we know that $h_\alpha(X)$ is decreasing with $\alpha\in (0,1]$, 
$\lim_{\alpha\rightarrow 0^+} h_\alpha(X)=-\log X$ and $1-X=h_1(X)\leq h_\alpha(X)\leq -\log X$. 
Applying the monotone convergence theorem to $h_1-h_{\alpha}$, we obtain
$$
\lim_{\alpha\rightarrow 0^+}\mathbb{E} h_\alpha(X)=-\mathbb{E} \log X.
$$
From the condition that $\mathbb{E}X^\alpha\geq c^\alpha $ for all $\alpha>0$, we have
$$
\lim_{\alpha\rightarrow 0^+}\mathbb{E}h_\alpha(X)\leq \lim_{\alpha\rightarrow 0^+}\frac{1-c^\alpha}{\alpha}=-\log c.
$$
In summary we get $\mathbb{E} \log X\geq \log c.$
\end{proof}
Lemma \ref{lem:NM-LOG}$(ii)$ translates logarithmic KNRS‑smoothness conditions (see Definition \ref{def:smooth}) into positive moment conditions, which are easier to manipulate via Hölder‘s inequality.  
\begin{prop}\label{def:smooth-alpha}
Let $H$ be a graph and $R\subset S \subseteq V(H)$. Then $(H,S,R)$ is {KNRS-smooth} if and only if $H[R]$ is KNRS and for any reals $p,\delta,\alpha \in (0,1)$ and every $p$-locally dense graphon $W\geq \delta$, the following statements hold,
\begin{itemize}
\item[($a$)] $\displaystyle{
\int_{[0,1]^{|R|}}\frac{\prod_{\{i,j\}\in E(H[R])}W(x_i,x_j)}{t(H[R],W)}t_{R}(H[S],W;x_R)^\alpha \prod_{i\in R} \dd x_i \geq  p^{\alpha\cdot \left(e(H[S])-e(H[R])\right)}}$;
\item[($b$)]  $\displaystyle{\int_{[0,1]^{|S|}}\frac{\prod_{\{i,j\}\in E(H[S])}W(x_i,x_j)}{t(H[R],W)\cdot t_{R}(H[S],W;x_R)} t_S(H,W;x_S)^\alpha\prod_{i\in S}\dd x_i
\geq ~p^{\alpha\cdot (e(H)-e(H[S]))}}$,
\end{itemize}
\end{prop}
Recall the Remark \ref{rm:1}. We get the following remark.
\begin{remark}
$(H,S,\emptyset)$ is {\it KNRS-smooth} if $H[S]$ is KNRS and
$$\int_{[0,1]^{|S|}}\frac{\prod_{\{i,j\}\in E(H[S])}W(x_i,x_j)}{t(H[S],W)}  t_S(H,W;x_S)^\alpha \prod_{j\in S}\dd x_j
\geq {p^{\alpha (e(H)-e(H[S]))}},$$ for all $\alpha \in (0,1)$; 
$(H,V(H),\emptyset)$ is {\it KNRS-smooth} if and only if $H$ is KNRS.
\end{remark}
\subsection{Weighted-KNRS graph is vertex-smooth}
In what follows, we prove a vertex-smoothness property of weighted-KNRS graphs. In the context of Sidorenko's conjecture, Li and Szegedy \cite{li_logarithimic_2011} showed that a graph is Sidorenko if and only if it is vertex-smooth via the law of large numbers and the tensor-power trick. Brada\v{c}, Sudakov, and Wigderson\cite{bradac_counting_2024} pointed out that the class of locally dense graphons is not closed under the tensor-power operation. The vertex-smoothness for weighted-KNRS graphs is intuitive from its definition. We obtain a short proof by Lemmas \ref{lem:vertex-key-negative} and \ref{lem:NM-LOG}.
\begin{theorem}\label{thm:vertex-smooth}
  If $H$ is a weighted-KNRS graph, then $(H,\{v\},\emptyset)$ is KNRS-smooth for each $v\in V(H)$.
\end{theorem}
\begin{proof}
Assume that $V(H)=[n]$. For some reals $p,\delta\in (0,1]$, let $W$ be a $p$-locally dense graphon with $W\geq \delta$. It suffices to prove for each real $\alpha >0$ that 
\begin{align*}
    \int_{0}^1 t_{v}(H,W;x)^{\alpha}\dd x\geq p^{\alpha e(H)}.
\end{align*}
Apply Lemma \ref{lem:vertex-key-negative} with every function in $\textbf{f}$ being the constant $1$. We get 
\begin{align}\label{eq:before-smooth}
    \int_0^1 \left(\frac{1}{t_{v}(H,W;x)}\right)^{\frac{1}{n-1}}\dd x\leq \left(\frac{1}{p}\right)^{\frac{e(H)}{n-1}}.
\end{align}
Let $X$ be a random variable chosen uniformly from $[0,1]$. Let $\mu$ the associated probability measure. Then from (\ref{eq:before-smooth}), we have 
$$ \mathbb{E}_\mu t_{v}(H,W;X)^{-\frac{1}{n-1}}\leq \left(\frac{1}{p}\right)^{\frac{e(H)}{n-1}}.$$
By Lemma \ref{lem:NM-LOG}, for any real $\alpha>0$, we get
$$ \int_{0}^1 t_{v}(H,W;x)^{\alpha}\dd x=\mathbb{E}_\mu t_{v}(H,W;X)^{\alpha}\geq p^{\alpha\cdot e(H)}.$$
This completes the proof.
\end{proof}

\subsection{Gluing on KNRS-smooth subgraphs}
\begin{lemma}\label{lem:glue}
    Let $H_1$ and $H_2$ be graphs, where $S=V(H_1)\cap V(H_2)$ and $E(H_1[S])=E(H_2[S])$. Let $H$ be the graph with $V(H)=V(H_1)\cup V(H_2)$ and $E(H)=E(H_1)\cup E(H_2)$. Set $F:=H[S]$. If there exists  $R\subset S$ such that 
    $(H_i,S,R)$ is KNRS-smooth for $i=1,2$, then $(H,S,R)$ is also KNRS-smooth.
\end{lemma}
\begin{proof}
Let $W$ be a $p$-locally dense and $\delta$-bounded graphon for some reals $p,\delta\in (0,1]$.
Since $(H_i,S,R)$ is KNRS-smooth for $i=1,2$, we have
\begin{itemize}
\item[($a$)] $t(F[R],W)\geq p^{e(F[R])}$;
\item[($b$)] $\displaystyle{
\int_{[0,1]^{|R|}}\frac{\prod_{\{a,b\}\in E(F[R])}W(x_a,x_b)}{t(F[R],W)}\log t_{R}(F,W;x_R) \prod_{i\in R} \dd x_i \geq {(e(F)-e(F[R])}\log p}$;
\item[($c$)]  $\displaystyle{\int_{[0,1]^{|S|}}\frac{\prod_{\{a,b\}\in E(F)}W(x_a,x_b)}{t(F[R],W)\cdot t_{R}(F,W;x_R)} \log t_S(H_j,W;x_S)\prod_{i\in S}\dd x_i
\geq {(e(H_j)-e(F))}\log p}$ \\for $j=1,2$.
\end{itemize}
Note that $t_{S}(H,W;x_S)=t_{S}(H_1,W;x_S)\cdot t_{S}(H_2,W;x_S)$. We get
$$
\log t_{S}(H,W;x_S)=\log t_{S}(H_1,W;x_S)+\log t_{S}(H_2,W;x_S).$$
Therefore
\begin{align*}
    &\int_{[0,1]^{|S|}}\frac{\prod_{uv\in E(F)}W(x_u,x_v)}{t(H[R],W)\cdot t_R(F,W;x_R)} \log t_{S}(H,W;x_S)\prod_{u\in S}\dd x_u\\
    \geq &\sum_{i=1}^2{(e(H_i)-e(F))}\log p=(e(H)-e(F))\log p.
\end{align*}
Together with $(a)$ and $(b)$, we know that $(H,S,R)$ is KNRS-smooth.
\end{proof}
\subsection{Gluing KNRS-smooth graphs to edge-transitive Sidorenko graphs}
\begin{theorem}\label{thm:edge-transitive}
Let $H,H_1,H_2,\ldots,H_{m}$ be vertex-disjoint graph, where $H$ is edge-transitive and Sidorenko with $E(H)=\{h_1,h_2,\ldots,h_m\}$, $h_i=\{a_i,b_i\}$ and $(H_i,\{u_i,v_i\},\emptyset)$ is KNRS-smooth for all $i\in [1,m]$. Let $G$ be the simple graph obtained from $H$ by gluing $H_1,H_2,\ldots, H_m$ onto $H$, identifying $u_i$ with $a_i$, and $v_i$ with $b_i$. If $t_{\{u_i,v_i\}}(H_i,W;x,y)=t_{\{u_i,v_i\}}(H_i,W;y,x)$ for all graphon $W$ and for any $x,y\in [0,1]$, then $G$ is KNRS.  
\end{theorem}
\begin{proof}
We may assume that $W$ be a $p$-locally dense graphon with $W\geq \delta$ for some $p,\delta \in (0,1]$. Let $\alpha\in (0,1]$.
Since $(H_i,\{u_i,v_i\},\emptyset)$ is KNRS-smooth, for each $i\in [1,m]$, there holds
\[
\int_{[0,1]^{2}} \frac{W(x_{u_i},x_{v_i})}{t(K_2,W)} \left(\int\prod_{ab\in E(H_i)\setminus \{u_i,v_i\}} W(x_a,x_b)\prod_{a\in V(H_i)\setminus\{u_i,v_i\}} \dd x_a \right)^\alpha  \prod_{a\in \{u_i,v_i\}} \dd x_a \geq p^{\alpha(e(H_i)-1)}.
\]
Let $F$ be the graph obtained by gluing all $H_i$ together, identifying  $u_i (1\leq i\leq m)$ into a vertex $u$, and identifying $v_i (1\leq i\leq m)$ into a vertex $v$. By Lemma \ref{lem:glue}, $(F,\{u,v\},\emptyset)$ is KNRS-smooth. Therefore for any $\alpha \in (0,1]$, we have
\begin{equation}\label{eq:midF}
    \int_0^1\frac{W(x,y)}{t(K_2,W)} t_{\{u,v\}}(F,W;x,y)^{\alpha} \dd x \dd y \geq p^{{\alpha}(e(F)-1)}=p^{{\alpha}(\sum_{i=1}^m e(H_i)-m)}.
\end{equation}
Define
$$U(x,y):=W(x,y)\prod_{j=1}^m t_{\{u_j,v_j\}}(H_j,W;x,y)^{\frac{1}{m}}.$$
We see that $U(x,y)=U(y,x)$ according to the symmetry condition that $t_{\{u_i,v_i\}}(H_i,W;x,y)=t_{\{u_i,v_i\}}(H_i,W;y,x)$ for all $x,y\in [0,1]$.
Thus $U$ is a graphon. Hence apply (\ref{eq:midF}) by taking $\alpha=\frac{1}{m}$, 
\begin{align*}
    t(K_2,U)=&~t(K_2,W)\cdot\int_{[0,1]^2}\frac{W(x,y)}{t(K_2,W)}\prod_{i=1}^m t_{\{u_i,v_i\}}(H_i,W;x,y)^{\frac{1}{m}} \dd x \dd y \\
    =&~t(K_2,W)\cdot\int_{[0,1]^2}\frac{W(x,y)}{t(K_2,W)} t_{\{u,v\}}(F,W;x,y)^{\frac{1}{m}} \dd x \dd y\\
    \geq &~p^{\frac{1}{m}(\sum_{i=1}^m e(H_i)-m)+1}.
\end{align*}

Let $\Phi$ be the automorphism group of $H$. Recall that $H$ is edge-transitive. For any edges $h_i$ and $h_j$, the number of automorphisms sending the edge $h_j$ to the edge $h_i$ is  $\frac{|\Phi|}{m}$, which is independent of $h_j$ and $h_i$. 
For each $\phi \in \Phi$,
\begin{align*}
    t(G,W)=& \int_{[0,1]^{|V(H)|}}\prod_{i=1}^m W(x_{\phi(a_i)},x_{\phi(b_i)}) \cdot t_{\{u_i,v_i\}}(H_i,W;x_{\phi(a_i)},x_{\phi(b_i)})\prod_{u\in V(H)}\dd x_u.
\end{align*}
Averaging over all the automorphisms, we get
\begin{align*}
    t(G,W)\geq & \int_{[0,1]^{|V(H)|}} \left(\prod_{i=1}^m W(x_{a_i},x_{b_i})\right)\cdot \left(\prod_{j=1}^m\prod_{\phi\in\Phi } t_{\{u_j,v_j\}}(H_j,W;x_{\phi(a_j)},x_{\phi(b_j)})^\frac{1}{|\Phi|}\right)\prod_{u\in V(H)}\dd x_u\\
    =&\int_{[0,1]^{|V(H)|}} \left(\prod_{i=1}^m W(x_{a_i},x_{b_i})\right)\cdot \left(\prod_{j=1}^m\prod_{i=1}^m t_{\{u_j,v_j\}}(H_j,W;x_{a_i},x_{b_i})^\frac{1}{m}\right)\prod_{u\in V(H)}\dd x_u\\
    =& \int_{[0,1]^{|V(H)|}} \prod_{i=1}^m U(x_{a_i},x_{b_i}) \prod_{u\in V(H)}\dd x_u\\
    =& t(H,U) \geq t(K_2,U)^m
    \geq p^{m\cdot (\frac{1}{m}(\sum_{i=1}^m e(H_i)-m)+1)}=p^{e(G)}.
\end{align*}
The last line holds since $H$ is Sidorenko and $e(G)=\sum_{i=1}^m e(H_i)$.
The proof is complete.
\end{proof}

\begin{cor}\label{cor:C4-plus}
Gluing cliques to edges of an edge-transitive Sidorenko graphs produces KNRS graphs. In particular, the graph \tikz[scale=.5, baseline=4pt, every node/.style={circle, draw, fill=black, inner sep=.8pt}]{\draw (0,0) node (a) {} -- (1,0) node (b) {} -- (1,1) node (c) {} -- (0,1) node (d) {} -- cycle; \draw (a) -- (-.5,.5) node {} -- (d); \draw (b) -- (1.5,.5) node {} -- (c);} is KNRS. 
\end{cor}
\begin{proof}
Let $F$ be a clique of order $k\geq 2$ and let $uv$ is an edge of $F$. Then
$t_{\{u,v\}}(F,W;x,y)=t_{\{u,v\}}(F,W;y,x)$ for all $x,y\in [0,1]$.
By Theorem \ref{thm:clique-smooth}, $(F,\{u,v\},\emptyset)$ is KNRS-smooth.  Then we complete the proof by Lemma \ref{lem:glue} and Theorems \ref{thm:edge-transitive}.
\end{proof}

\section{Cycles and Generalized Theta graphs}\label{sec:theta}
Let $\Theta$ be a generalized theta graph obtained by joining two vertices $u$ and $v$ with internally vertex-disjoint paths. If each path has an even (odd) number of edges, then we say $\Theta$ is even (odd). If $\Theta$ contains an odd cycle, then we say $\Theta$ is {\it mixed}. Both even and odd generalized theta graphs are bipartite and Sidorenko\footnote{The even case is by the Cauchy-Schwarz Inequality; the odd case can be proved by the strong-tree-decomposition framework developed in \cite{conlon_advances_2018}. See \cite{im_sidorenkos_2026} for more details.}. It is not known whether the mixed generalized theta graphs are KNRS. In this section, we obtain the KNRS property of all generalized theta graphs by showing that a shorter half path is KNRS-smooth in every cycle.
\subsection{Lemmas on paths of different lengths}
Let $W$ be a graphon. For $s\geq 1$, define
$$P_s(x_0,x_{s};W):=\int_{[0,1]^{s-1}} \prod_{i=0}^{s-1} W(x_i,x_{i+1})\prod_{j=1}^{s-1} \dd x_j,$$
and 
\[
d_s(x;W):=\int_{[0,1]} P_s(x,y;W) \dd y.
\]
When there is no ambiguity, we write $P_s(x_0,x_{s})$ instead if $P_s(x_0,x_{s};W)$, and $d_s(x)$ instead of $d_s(x;W)$. 
Set $d_0(x)=1$ for every $x\in [0,1]$. 
\begin{fact}\label{fact}
$\{x:d_s(x;W)>0\}\subseteq \{x:d_{s-1}(x;W)>0\}$ for every graphon $W$ and every integer $s\geq 1$. 
\end{fact}
\begin{proof}
 This is true when $s=1$. When $s\geq 2$, for each $x_0$ satisfying $d_s(x_0)>0$, there holds
\[
d_{s-1}(x_0)=\int_{[0,1]^{s-1}} \prod_{i=0}^{s-2} W(x_i,x_{i+1})\prod_{j=1}^{s-1} \dd x_j\geq \int_{[0,1]^{s}} \prod_{i=0}^{s-1} W(x_i,x_{i+1})\prod_{j=1}^{s} \dd x_j=d_s(x_0)>0.
\]
This completes the proof.
\end{proof}

\begin{lemma}\label{lem:Tf}
    Let $p\in (0,1]$ and let $W$ be a $p$-locally dense graphon. Then 
    \[\int_{\{x:~T_Wf(x)>0\}} \frac{f(x)}{(T_Wf)(x)} \dd x\leq \frac{1}{p}\]
    for every bounded measurable function $f:[0,1]\rightarrow \mathbb{R}_{\geq 0}$, where $(T_Wf)(x)=\int_{0}^1 W(x,y)f(y)\dd y.$
\end{lemma}
\begin{proof}
    If $W$ is $p$-locally dense, choose $H=K_2$, which is weighted-KNRS (by Lemma \ref{thm:v-transitive}). Assume $V(H)=\{u,v\}$. For any bounded measurable function $f$, define $\textbf{f}=(f,f)$. Then 
    $$
    (T_Wf)(x)=\int_0^1 W(x,y)f(y)\dd y =t_{v}(K_2,\textbf{f},W;x).
    $$
    By Inequality(\ref{eq:fNM}) in Lemma \ref{lem:vertex-key-negative}, we get
    \[
    \int_{\{x:~T_Wf(x)>0\}} \frac{f(x)}{(T_Wf)(x)}\dd x=\int_{\{x:~T_Wf(x)>0\}} \frac{f(x)}{t_{v}(K_2,\textbf{f},W;x)}\dd x\leq \frac{1}{p}.
    \]
\end{proof}

By applying Lemma \ref{lem:Tf} in different settings of $f$, we obtain additional lemmas for this section.
\begin{lemma}\label{lem:paths}
For each $p$-locally dense graphon $W$ and each $k\in \mathbb{N}^+$, we have
\vskip 5pt
\noindent$(i)$
$\displaystyle \int_{\{x:P_{k+1}(x,y;W)>0\}}\frac{P_k(x,y;W)}{P_{k+1}(x,y;W)}\dd x \leq \frac{1}{p}$ for all $y\in [0,1]$; \\
\vskip 5pt
\noindent$(ii)$
$\displaystyle\int_{\{x:d_{k}(x;W)>0\}}\frac{d_{k-1}(x;W)}{d_{k}(x;W)}\dd x \leq \frac{1}{p}$;\\
\vskip 5pt
\noindent$(iii)$
$\displaystyle\int_{\{x:d_k(x;W)>0\}}\frac{1}{d_{k}(x;W)^\frac{1}{k}}\dd x \leq \frac{1}{p}$ and the Lebesgue measure of $\{x:d_k(x;W)>0\}$ is $1$.
\end{lemma}
\begin{proof}[{\bf Proof of Lemma \ref{lem:paths}}]
Set $f_y(x):=P_k(x,y)$. Then $f_y(x)\in [0,1]$ and
    $$P_{k+1}(x,y)=\int_{[0,1]} W(x,z)P_k(z,y)\dd z=\int_{[0,1]} W(x,z)f_y(z)\dd z=(T_Wf_y)(x).$$
    Hence $(i)$ holds by Lemma \ref{lem:Tf}.
The statement $(ii)$ can be obtained similarly by applying Lemma \ref{lem:Tf} via setting $f(x):=d_{k-1}(x)$. 

To prove $(iii)$, recall the Fact \ref{fact}. We get for every $j$ with $1\leq j\leq k$ that
$$
\int_{\{x:d_{k}(x)>0\})}\frac{d_{j-1}(x)}{d_{j}(x)}\dd x \leq \int_{\{x:d_{j}(x)>0\})}\frac{d_{j-1}(x)}{d_{j}(x)}\dd x\leq \frac{1}{p}.
$$
Applying Hölder's Inequality and $(ii)$, we get
\begin{align*}
    &\int_{\{x:d_{k}(x)>0\})}\frac{1}{d_{k}(x)^\frac{1}{k}}\dd x \\
=&\int_{\{x:d_{k}(x)>0\})}\frac{1}{d_{1}(x)^\frac{1}{k}}\cdot \frac{d_{1}(x)^\frac{1}{k}}{d_{2}(x)^\frac{1}{k}} \cdots \frac{d_{k-1}(x)^\frac{1}{k}}{d_{k}(x)^\frac{1}{k}}\dd x \\
\leq & \left(\int_{\{x:d_{k}(x)>0\})}\frac{1}{d_{1}(x)}\dd x\right)^\frac{1}{k} \cdot \left(\int_{\{x:d_{k}(x)>0\})}\frac{d_{1}(x)}{d_{2}(x)}\dd x\right)^\frac{1}{k} \cdots \left(\int_{\{x:d_{k}(x)>0\})}\frac{d_{k-1}(x)}{d_{k}(x)}\dd x\right)^\frac{1}{k}
\leq \frac{1}{p}.
\end{align*}
By Corollary \ref{cor:clique-cycle-tree},  each path is weighted-KNRS. Therefore, applying Lemma \ref{lem:vertex-key-negative} to the $k$-edge path and the contant $1$ function vector $\textbf{f}$, we can see that the Lebesgue measure of $\{x:d_k(x;W)>0\}$ is $1$.
This completes the proof.
\end{proof} 
Let $F$ be a path of length $k$ in a cycle $C$ of length $2k+1$. 
According to Lemma \ref{lem:paths}($i$) and Lemma \ref{lem:NM-LOG}($i$), it is not hard to see that $(C,F,\emptyset)$ is KNRS-smooth. To prove the smoothness of a shorter half path in a cycle in general, we need to work on the other two locally dense graphons $V$ and $U$ derived from $W$. The graphon $U$ appears in \cite{chen_kohayakawa-nagle-rodl-schacht_2024} for verifying that graphs obtained by adding the same even number of vertices to each edge of a regular KNRS graph are KNRS.
\begin{lemma}\label{lem:P-d}
For any integers $s\geq 1$ and a real $\delta\in (0,1]$, let $W$ be a graphon satisfying $W(x,y)\geq \delta$ for all $x,y\in [0,1]$. Define $V,U:[0,1]^2\rightarrow \mathbb{R}_{\geq 0}$ with
 $$V(x,y):=\frac{\delta^{2k}\cdot P_{2k}(x,y;W)}{d_k(x;W) d_k(y;W)}\quad \text{for $k\in \mathbb{N}^+$}$$
 and $$U(x,y):=\frac{P_{2k+1}(x,y;W)}{d_k(x;W) d_k(y;W)}\quad \text{for $k\in \mathbb{N}$.}$$
 Then $V$ is a $\delta^{2k}$-locally dense graphon, and
 for every $y\in [0,1]$, there holds
 \begin{equation}\label{eq:V-even}
     \int_0^1 \frac{P_s(x,y;W)d_k(x;W)^2}{P_{s+2k}(x,y;W)} \dd x\leq 1 \quad \text{ for all $k\in \mathbb{N}$}.
 \end{equation}
 Moreover, if $W$ is $p$-locally dense, then $U$ is a $p$-locally dense graphon and for every $y\in [0,1]$, there holds
 \begin{equation}\label{eq:U-odd}
     \int_0^1 \frac{P_s(x,y;W)d_k(x;W)^2}{P_{s+2k+1}(x,y;W)} \dd x\leq  \frac{1}{p} \quad \text{ for all $k\in \mathbb{N}$}.
 \end{equation}
\end{lemma}
\begin{proof}
Note that both $V$ and $U$ are symmetric. Since $W\geq \delta$, we have for $k\in \mathbb{N}^+$ that
 $$0\leq V(x,y)=\frac{\delta^{2k}\cdot P_{2k}(x,y;W)}{d_k(x;W) d_k(y;W)}\leq \frac{\delta^{2k}}{\delta^{k}\cdot \delta^{k}}=1$$
 and 
 $$
 0\leq U(x,y)=\frac{\int_{[0,1]^2} P_k(x,z)W(z,z')P_k(z',y)\dd z \dd z'}{d_k(x;W) d_k(y;W)}\leq \frac{\int_{[0,1]^2} P_k(x,z)P_k(z',y)\dd z \dd z'}{d_k(x;W) d_k(y;W)}=1.
 $$
 Hence $V$ and $U$ are graphons.
 For any measurable set $A\subseteq [0,1]$ and any $k\in \mathbb{N}^+$, 
 \begin{align*}
     \int_{A\times A} V(x,y)\dd x \dd y&=\int_{A\times A} \frac{ \delta^{2k}\cdot\int_{0}^1 P_{k}(x,z;W)P_{k}(z,y;W)\dd z}{d_k(x;W) d_k(y;W)}\dd x \dd y\\
     &=\delta^{2k}\cdot\int_0^1 \left(\int_{A} \frac{ P_{k}(x,z;W)}{d_k(x;W) }\dd x\right)^2 \dd z\\
     &\geq \delta^{2k}\cdot\left( \int_{A}\int_0^1 \frac{ P_{k}(x,z;W)}{d_k(x;W) }\dd z \dd x\right)^2=\delta^{2k}\cdot|A|^2.
 \end{align*}
 So  $V$ is a $\delta^{2k}$-locally dense graphon. Given $y\in [0,1]$, set $f_y(x):=P_s(x,y)d_k(x)$.
 Applying Lemma \ref{lem:Tf} to $V$ and $f_y(\cdot)$, we get (\ref{eq:V-even}) for $k\in \mathbb{N}^+$ since
\begin{align*}
     \frac{1}{\delta^{2k}}\geq \int_0^1 \frac{f_y(x)}{(T_Vf_y)(x)}\dd x=&\int_0^1 \frac{P_s(x,y)d_k(x)}{\int_0^1 V(x,z)P_{s}(z,y)d_k(z)\dd z}\dd x\\
     =&\frac{1}{\delta^{2k}}\int_0^1 \frac{P_s(x,y)d_k(x)^2}{\int_0^1 P_{2k}(x,z)P_{s}(z,y)\dd z}\dd x\\
     =&\frac{1}{\delta^{2k}}\int_0^1 \frac{P_s(x,y)d_k(x)^2}{P_{s+2k}(x,y)}\dd x.
\end{align*}
When $k=0$,  (\ref{eq:V-even}) holds by the fact that $d_0(x;W)=1$.

Now assume that $W$ is $p$-locally dense. Let $A$ be a measurable subset of $[0,1]$. Set $f_A(z)=\int_A\frac{P_{k}(x,z)}{d_k(x)}\dd x$.
Apply Lemma \ref{lem:Reiher} to $W$ and $f_A(\cdot)$. We get
 \begin{align*}
     \int_{A\times A} U(x,y)\dd x \dd y&=\int_{A\times A} \frac{\int_0^1\int_0^1 P_{k}(x,z)W(z,z')P_{k}(z',y)\dd z\dd z'}{d_k(x) d_k(y)} \dd x \dd y\\
     &=\int_0^1\int_0^1 \left(\int_A\frac{P_{k}(x,z)}{d_k(x)}\dd x\right)W(z,z') \left(\int_A\frac{P_{k}(y,z')}{d_k(y)}\dd y\right)\dd z\dd z'\\
     &\geq p\left( \int_0^1 f_A(z) \dd z \right)^2=p\left(\int_A\int_0^1\frac{P_{k}(x,z)}{d_k(x)}\dd z\dd x\right)^2=p|A|^2.
 \end{align*}
 So $U$ is a $p$-locally dense graphon. Given $y\in [0,1]$, set $f_y(x):=P_s(x,y)d_k(x)$.
 Applying Lemma \ref{lem:Tf} to $U$ and $f_y(\cdot)$, we get (\ref{eq:U-odd}) since
\begin{align*}
     \frac{1}{p}\geq \int_0^1 \frac{f_y(x)}{(T_Uf_y)(x)}\dd x=&\int_0^1 \frac{P_s(x,y)d_k(x)}{\int_0^1 U(x,z)P_{s}(z,y)d_k(z)\dd z}\dd x\\
     =&\int_0^1 \frac{P_s(x,y)d_k(x)^2}{\int_0^1 P_{2k+1}(x,z)P_{s}(z,y)\dd z}\dd x\\
     =&\int_0^1 \frac{P_s(x,y)d_k(x)^2}{P_{s+2k+1}(x,y)}\dd x.
\end{align*}
The proof is complete.
\end{proof}
\subsection{Shorter half path is KNRS-smooth in cycles}
\begin{theorem}\label{thm:theta}
    Let $H$ be a cycle of length $s+t$ and $F$ be a path on $H$ of length $s$ between vertices $u$ and $v$. If $t\geq s$, then $(H,V(F),\{u\})$ is KNRS-smooth.
\end{theorem}
\begin{proof}
Let $W$ be a $p$-locally dense graphon satisfying $W(x,y)\geq \delta>0$ for all $x,y\in [0,1]$. Fix an integer $s\geq 1$ and a real $\alpha\in (0,1)$. For each integer $t\geq s$, define
\[
U_{t}:=\int_0^1\int_0^1\frac{P_s(x,y;W)}{d_s(x;W)}P_t(x,y;W)^\alpha\dd y\dd x.
\]
By Lemma \ref{lem:P-d}, for any $k\in \mathbb{N}$, and $y\in [0,1]$, we have
\begin{align}\label{eq:even}
1\geq \int_0^1 \frac{P_s(x,y;W)d_k(x;W)^2}{P_{s+2k}(x,y;W)} \dd x
\end{align}
and
\begin{align}\label{eq:odd}
\frac{1}{p}\geq \int_0^1 \frac{P_s(x,y;W)d_k(x;W)^2}{P_{s+2k+1}(x,y;W)} \dd x.
\end{align}
Assume that $t=s+2k+\tau$ for some $k\in \mathbb{N}$ and $\tau\in\{0,1\}$. 
Combine (\ref{eq:even}) and (\ref{eq:odd}) together. We get for each $y\in [0,1]$ that
\begin{align}\label{eq:together}
    1\geq {p^{\tau\alpha}}\left(\int_{0}^1 \frac{P_s(x,y;W)d_k(x;W)^2}{P_{t}(x,y;W)} \dd x\right)^\alpha
\end{align}
Applying (\ref{eq:together}) together with H\"older's Inequality, we get
\begin{align*}
 U_{t}=&\int_0^1\left(\int_0^1\frac{P_s(x,y;W)}{d_s(x;W)}P_t(x,y;W)^\alpha\dd x\right)\cdot 1~ \dd y   \\
  \geq & \int_0^1\left(\int_0^1\frac{P_s(x,y;W)}{d_s(x;W)}P_t(x,y;W)^\alpha\dd x\right) \cdot \left(\int_0^1 \frac{P_s(x,y;W)d_k(x;W)^2}{P_{t}(x,y;W)} \dd x\right)^\alpha\cdot p^{\tau\alpha}~\dd y \\
\geq &~p^{\tau\alpha}\cdot \int_0^1\left[\int_{0}^1\frac{P_s(x,y;W)^\frac{1}{1+\alpha}}{d_s(x;W)^\frac{1}{1+\alpha}}P_{t}(x,y;W)^\frac{\alpha}{1+\alpha}\cdot \frac{P_s(x,y;W)^\frac{\alpha}{1+\alpha}d_k(x;W)^\frac{2\alpha}{1+\alpha}}{P_{t}(x,y;W)^\frac{\alpha}{1+\alpha}} \dd x\right]^{1+\alpha}\dd y\\
    \geq & ~p^{\tau\alpha}\cdot\left[\int_0^1\int_0^1\frac{P_s(x,y;W)\cdot d_k(x;W)^\frac{2\alpha}{1+\alpha}}{d_s(x;W)^\frac{1}{1+\alpha}}\dd y\dd x\right]^{1+\alpha}\\ =&~p^{\tau\alpha}\cdot\left(\int_0^1 d_s(x;W)^\frac{\alpha}{1+\alpha}\cdot d_k(x;W)^\frac{2\alpha}{1+\alpha}\dd x\right)^{1+\alpha}
\end{align*}
By Lemma \ref{lem:paths}, 
\begin{equation*}
    1\geq \int_0^1 \frac{p}{d_j(x;W)^{\frac{1}{j}}} \dd x  \quad \text{for $j\in \mathbb{N}^+$. }
\end{equation*}
Applying Lemma \ref{lem:NM-LOG}($i$) for $j=s$, we get 
$\int_0^1 d_s(x;W)^\frac{\alpha}{1+\alpha} \dd x \geq p^\frac{s\alpha}{1+\alpha}$. 
If $k=0$, then
\[U_{t}\geq ~p^{\tau\alpha}\cdot\left(\int_0^1 d_s(x;W)^\frac{\alpha}{1+\alpha}
\dd x\right) ^{1+\alpha} \geq p^{(\tau+s)\alpha}=p^{t\alpha}.\]

Now assume that $k\geq 1$. Set $\beta:=1+\alpha+s\alpha+2k\alpha$. Choose $j=s,k$ and apply H\"older's Inequality. We get
\begin{align*}
    U_{t}\geq&~p^{\tau\alpha}\left(\int_0^1 d_s(x;W)^\frac{\alpha}{1+\alpha}\cdot d_k(x;W)^\frac{2\alpha}{1+\alpha}\dd x\right)^{1+\alpha}\left(\int_0^1 \frac{p}{d_s(x;W)^{\frac{1}{s}}} \dd x\right)^{s\alpha} \left(\int_0^1 \frac{p}{d_k(x;W)^{\frac{1}{k}}} \dd x\right) ^{2k\alpha}\\
    \geq&~p^{\tau\alpha}\left(\int_0^1 d_s(x;W)^\frac{\alpha}{\beta}\cdot d_k(x;W)^\frac{2\alpha}{\beta}\cdot\frac{p^{\frac{s\alpha}{\beta}}}{d_s(x;W)^{\frac{\alpha}{\beta}}} \cdot \frac{p^{\frac{2k\alpha}{\beta}}}{d_k(x;W)^{\frac{2\alpha}{\beta}}} \dd x\right) ^{\beta}\\
    =& ~p^{\tau\alpha}\cdot \left(\int_0^1 p^{\frac{s\alpha}{\beta}}\cdot p^{\frac{2k\alpha}{\beta}}\dd x\right)^{\beta}
=p^{\alpha(s+2k+\tau)}=p^{t\alpha}.
\end{align*} 
Note that $t(K_1,W)=1$. To show that $(H,V(F),\{v\})$ is KNRS-smooth, it is left prove that
\begin{equation*}
    \int_0^1 t_v(F,W;x)^{\alpha} \dd x \geq p^{s\alpha}.
\end{equation*}
This is true by Lemmas \ref{lem:paths}($iii$) and \ref{lem:NM-LOG}($i$) since $t_v(F,W;x)=d_s(x;W)$.  
The proof is complete.
\end{proof}

\begin{cor}\label{cor:theta}
    Any generalized theta graph, obtained by joining two fixed vertices with an arbitrary number of internally vertex-disjoint paths of arbitrary lengths, is KNRS.
\end{cor}
\begin{proof}
   Let $\Theta$ be a generalized Theta graph. If $\Theta$ is a path or a cyle, then there is nothing to prove. We may assume that $\Theta$ is obtained by joining $k\geq 3$ internally vertex-disjoint paths $P_1,P_2,\ldots,P_k$ between two vertices $u$ and $v$, and $P_1$ is a shortest path. Set $C_i:=P_1\cup P_i$ for $1\leq i\leq k$. Then $(C_i,P_1,v)$ is KNRS-smooth according to Theorem \ref{thm:theta}. Since $\Theta$ can be obtained by gluing $C_2,C_3,\ldots,C_k$ on $P_1$. The triple $(\Theta,P_1,\{v\})$ is KNRS-smooth according to Lemma \ref{lem:glue}. This implies that $\Theta$ is KNRS by Lemma \ref{lem:smooth2KNRS}.
\end{proof}

\section{Cliques and Chordal graphs}\label{sec:chordal}
\subsection{Sub-clique is KNRS-smooth in cliques}
\begin{lemma}\label{lem:clique}
Let $W$ be a $p$-locally dense graphon and $f:[0,1]\rightarrow \mathbb{R}$ be a bounded function satisfying $W\geq \delta$ and $f\geq \delta$ for some constant $\delta\in (0,1]$. Set $\Gamma:=\displaystyle{\int_0^1 f(x) \dd x}$.
Define $L_0:=1$, $L_1:=\Gamma$ and 
$$
L_k:=t(K_k,f,W)\quad \text{for each integer $k\geq 2$.}
$$
 Then for all $j\geq 0$, we have
\[
L_{j+2}\geq p\cdot \frac{L_{j+1}^2}{L_{j}}.
\]

\end{lemma}
\begin{proof}
The case $j=0$ holds by Lemma \ref{lem:Reiher}. Now assume $j\geq 1$. Fix $\textbf{x}=(x_1,x_2,\ldots,x_{j})$, define
$$g_{\textbf{x}}(y)=f(y)\cdot \prod_{i=1}^{j}W(y,x_i).$$
Applying Lemma \ref{lem:Reiher} and Jensen's Inequality, we get
    \begin{align*}
        L_{j+2}&=\int_{[0,1]^j} \prod_{i=1}^j f(x_i)\prod_{1\leq a<b\leq j}W(x_a,x_b)\left(\int_0^1\int_0^1 g_{\textbf{x}}(x_{j+1}) W(x_{j+1},x_{j+2}) g_{\textbf{x}}(x_{j+2})\dd x_{j+1} \dd x_{j+2}\right)\prod_{i=1}^{j} \dd x_i\\
        &\geq p\cdot L_j\int_{[0,1]^j} \frac{\prod_{i=1}^j f(x_i)\prod_{1\leq a<b\leq j}W(x_a,x_b)}{L_j}\left(\int_0^1 g_{\textbf{x}}(x_{j+1})\dd x_{j+1}\right)^2\prod_{i=1}^{j} \dd x_i\\
        &\geq p\cdot L_j\left(\int_{[0,1]^{j+1}} \frac{\prod_{i=1}^j f(x_i)\prod_{1\leq a<b\leq j}W(x_a,x_b)}{L_j}g_{\textbf{x}}(x_{j+1})\prod_{i=1}^{j+1} \dd x_i\right)^2\\
        &=p\cdot L^{-1}_j\left(\int_{[0,1]^{j+1}} \prod_{i=1}^{j+1} f(x_i)\prod_{1\leq a<b\leq j+1}W(x_a,x_b)\prod_{i=1}^{j+1} \dd x_i\right)^2=p\cdot \frac{L_{j+1}^2}{L_j}.
    \end{align*}
    This completes the proof.
\end{proof}
In what follows, we prove that each subclique is KNRS-smooth in a large clique, which is used in the proof of Corollary \ref{cor:C4-plus}.
\begin{theorem}\label{thm:clique-smooth}
 Let $H$ be a complete graph with $V(H)=[n]$ and $S=[s]$, then $(H,S,\emptyset)$ is KNRS-smooth.
\end{theorem}
\begin{proof}
The case that $s=1$ holds by Theorem \ref{thm:vertex-smooth}, since $K_n$ is weighted-KNRS. If $S=V(H)$, then according to Proposition \ref{def:smooth-alpha}, the KNRS-smoothness of $(H,S,\emptyset)$ is the same as the KNRS property of $K_n$.
Now assume that $2\leq s\leq n-1$. 

Let $W$ be a $p$-locally dense graphon satisfying that $W\geq \delta$ for some $p,\delta\in (0,1]$. Let $F$ be the complete graph on the vertex-set $[n]\setminus [s-1]$. Let $\alpha$ be an arbitrary real in $(0,1]$. 
Set $$L_s:=t(K_s,W)$$
   and
   $$
   U_\alpha:=\int_{[0,1]^{s}} \frac{\prod_{\{i,j\}\in \binom{[s] }{2}}W(x_i,x_j)}{L_s}\left(\int_{[0,1]^{n-s}}\prod_{\{i,j\}\in \binom{[n]}{2}\setminus \binom{[s]}{2}}W(x_i,x_j) \prod_{i=s+1}^{n}\dd x_{i}\right)^\alpha\prod_{i=1}^{s}\dd x_{i}.
   $$
   
Fix $\textbf{x}=(x_1,x_2,\ldots,x_{s-1})\in [0,1]^{s-1}$. Set $$f_{\textbf{x}}(y):=\prod_{i\in [s-1]}W(x_i,y), 
   \quad
   d(\textbf{x}):=\int_{[0,1]} f_{\textbf{x}}(y) \dd y$$
and 
$$V_\alpha(\textbf{x}):=\frac{1}{d(\textbf{x})}\int_{[0,1]} f_\textbf{x}(x_s)\cdot t_{\{s\}}(F,f_{\textbf{x}},W;x_s))^\alpha \dd x_{s}.$$
   Recall that
   $$
  t_{\{s\}}(F,f_{\textbf{x}},W;x_s))=\int_{[0,1]^{n-s}} \prod_{s+1\leq a\leq n} f_{\textbf{x}}(x_a) \prod_{s\leq i<j\leq n}W(x_i,x_j)\prod_{i=s+1}^{n}\dd x_{i}.
   $$
We get
\[
U_\alpha=\int_{[0,1]^{s-1}} \frac{\prod_{\{i,j\}\in \binom{[s-1] }{2}}W(x_i,x_j)}{L_s}\cdot V_{\alpha}(\textbf{x})\cdot d(\textbf{x})  \prod_{i=1}^{s-1}\dd x_{i}.
\]
Let $X_s$ be a random variable on $[0,1]$ with probability density $\frac{f_\textbf{x}(x_{s})}{d(\textbf{x})}$ at $x_s$. Let $\mu_{\textbf{x}}$ be the associated probability measure. Since $F\cong K_{n-s+1}$ is weighted-KNRS, by Lemma \ref{lem:vertex-key-negative},
\begin{align*}
    \mathbb{E}_{\mu_{\textbf{x}}} t_{\{s\}}(F,f_{\textbf{x}},W;X_s)^{-\frac{1}{n-s}}=&~d(\textbf{x})^{-1}\int_0^1 \frac{f_\textbf{x}(x_s)}{t_{\{s\}}(F,f_{\textbf{x}},W;x_s)^{\frac{1}{n-s}}}\dd x_s\\
    \leq &~d(\textbf{x})^{-1}\cdot \left(\frac{1}{p}\right)^{\frac{\binom{n-s+1}{2}}{n-s}}=\left(d(\textbf{x})^{n-s}\cdot p^{\binom{n-s+1}{2}}\right)^{-\frac{1}{n-s}}.
\end{align*}
Applying Lemma \ref{lem:NM-LOG} to $\mu_{\textbf{x}}$ and $t_{\{s\}}(F,f_{\textbf{x}},W;X_s)$, we get 
\[
V_\alpha(\textbf{x})=\mathbb{E}_{\mu_{\textbf{x}}} t_{\{s\}}(F,f_{\textbf{x}},W;X_s)^\alpha\geq \left(d(\textbf{x})^{n-s}\cdot p^{\binom{n-s+1}{2}}\right)^\alpha.
\]
   Then 
    \begin{align*}
        U_\alpha=&\int_{[0,1]^{s-1}} \frac{\prod_{\{i,j\}\in \binom{[s-1] }{2}}W(x_i,x_j)}{L_s}\cdot V_{\alpha}(\textbf{x})\cdot d(\textbf{x})  \prod_{i=1}^{s-1}\dd x_{i}\\
        \geq &\int_{[0,1]^{s-1}} \frac{\prod_{\{i,j\}\in \binom{[s-1] }{2}}W(x_i,x_j)}{L_s}d(\textbf{x})^{\alpha(n-s)+1}\cdot p^{\alpha\binom{n-s+1}{2}}\prod_{i=1}^{s-1}\dd x_{i}\\
       =&~p^{\alpha\binom{n-s+1}{2}}\cdot \frac{L_{s-1}}{L_s}\int_{[0,1]^{s-1}} \frac{\prod_{\{i,j\}\in \binom{[s-1] }{2}}W(x_i,x_j)}{L_{s-1}}d(\textbf{x})^{\alpha(n-s)+1}\prod_{i=1}^{s-1}\dd x_{i}.
    \end{align*}
 Let $\textbf{X}=(X_1,X_2,\ldots,X_{s-1})$ be a random variable vector on $[0,1]^{s-1}$ with probability density ${L_{s-1}^{-1}\cdot \prod_{\{i,j\}\in \binom{[s-1] }{2}}W(x_i,x_j)}$ at $(x_1,x_2,\ldots,x_{s-1})$. Let $\nu$ be the associated probability measure. Then 
 \[
 \mathbb{E}_\nu d(\textbf{X})=\int_{[0,1]^s} {L_{s-1}^{-1}\cdot \prod_{\{i,j\}\in \binom{[s-1] }{2}}W(x_i,x_j)} \prod_{i\in [s-1]}W(x_i,x_s) \prod_{i=1}^s \dd x_i=\frac{L_s}{L_{s-1}}.
 \]
 By Jensen's Inequality, we get
  \[
  \mathbb{E}_\nu (d(\textbf{X}))^{\alpha(n-s)+1} \geq (\mathbb{E}_\nu d(\textbf{X}))^{\alpha(n-s)+1}=\left(\frac{L_s}{L_{s-1}}\right)^{\alpha(n-s)+1}.
  \]
  Therefore applying Lemma \ref{lem:clique}, we get 
\begin{align*}
     U_\alpha\geq &~p^{\alpha\binom{n-s+1}{2}}\cdot \frac{L_{s-1}}{L_s}\mathbb{E}_\nu (d(\textbf{X}))^{\alpha(n-s)+1}\\
     \geq &~p^{\alpha\binom{n-s+1}{2}}\cdot \left(\frac{L_s}{L_{s-1}}\right)^{\alpha(n-s)}\\
     \geq&~ p^{\alpha\binom{n-s+1}{2}}\cdot\left(p^{s-2}\cdot \frac{L_2}{L_1}\right)^{\alpha(n-s)}\\
     =&p^{\alpha\binom{n-s+1}{2}}\cdot\left(p^{s-2}\cdot t(K_2,W)\right)^{\alpha(n-s)}
     \geq~ p^{\left(\binom{n}{2}-\binom{s}{2}\right)\cdot \alpha}.
\end{align*}
This completes the proof.
\end{proof}
Let $H_1$ and $H_2$ be two cliques of order at least $s$. Glue $H_1$ onto $H_2$ on a clique of order $k$ with $s-1\geq k\geq 1$. According to Theorem \ref{thm:clique-smooth} and Lemma \ref{lem:glue}, $H$ is KNRS. In general, Lee \cite{lee_graph_2021} asked whether every chordal graph is KNRS. The following context is devoted to this question.
\subsection{Clique-tree-decomposable graphs}
\begin{definition}
    A tree-decomposition of a graph $H$ is a pair $(\mathcal{F},\mathcal{T})$ with the following requirements:
    \begin{enumerate}
        \item $\bigcup_{X\in \mathcal{F}} X=V(H)$ and for each edge $uv\in E(H)$, there is an $X\in \mathcal{F}$ such that $uv\in E(H[X])$;
        \item $\mathcal{T}$ is a tree with the vertex set $V(\mathcal{T})=\mathcal{F}$;
        \item for $X,Y,Z\in \mathcal{F}$, if $Z$ lies on the unique path from $X$ to $Y$ on $\mathcal{T}$, then $X\cap Y\subseteq Z$.
    \end{enumerate}
\end{definition}
\begin{definition}
    Let $J$ be a graph. A graph $H$ is called {\it $J$-decomposable} if 
    $H$ has a tree-decomposition $(\mathcal{F},\mathcal{T})$ with the following requirements:
    \begin{enumerate}
        \item $H[X]\cong J$ for each $X\in \mathcal{F}$;
        \item For any $X,Y\in \mathcal{F}$ with $X\cap Y\neq \emptyset$, there is an isomorphism between $H[X]$ and $H[Y]$ fixing $X\cap Y$.
    \end{enumerate}
\end{definition}
\begin{theorem}\label{thm:k-chordal}
   Let $H$ be a $K_k$-decomposable graph for some integer $k\geq 2$. Then $H$ is weighted-KNRS.
\end{theorem}
\begin{proof}
By Lemma \ref{lem:disjoint}, it suffices to consider the case that $H$ is connected. Assume $V(H)=[n]$ with $n\geq 2$. Let $(\mathcal{F},\mathcal{T})$ be a tree-decomposition of $H$ rooted on $R=\{u_1,u_2,\ldots,u_k\}\in \mathcal{F}$ with $k\geq 2$ and $H[Z]\cong K_k$ for each $Z\in \mathcal{F}$. According to the definition of tree-decomposition, we have $|Y\cap Z|\geq 1$ for each pair $(Y,Z)\in E(\mathcal{T})$.

Let $W$ be a $p$-locally dense graphon and let $\textbf{f}=(f_1,f_2,\ldots,f_n)$ be a vector of measurable bounded functions. By Lemma \ref{lem:delta}, we may further assume that $W\geq \delta$  and  $f_i\geq \delta$ ($1\leq i\leq n$) for some constant $\delta>0$.  
Define
$$f(x):=\prod_{i\in [n]} f_i(x)^{\frac{1}{n}}, \quad \text{and} \quad L_\ell:=t(K_\ell,f,W)\quad \text{for each $\ell \in [k]$}.$$
For any $S\subseteq Z\in \mathcal{F}$ with $|S|\geq 1$, define $$h_k(x_S):=\prod_{i\in S} f(x_{i}) \cdot \prod_{\{a,b\}\in \binom{S}{2}}  W(x_{a},x_{b})\cdot t_S(H[Z],f,W;x_S).$$
In particular, $$\displaystyle{h_k(x_Z):=\prod_{i\in Z} f(x_{i}) \cdot \prod_{\{a,b\}\in \binom{Z}{2}}  W(x_{a},x_{b}).}$$ 
Note that for $S\subseteq V(H)$, any $Y\in \mathcal{F}$ containing $S$ must induce a $k$-clique in $H$. So the rooted density $t_S(H[Z],f,W;x_S)$ used to define 
$h_k(x_S)$ is independent of the choice of $Z$. 
For any $S\subseteq Z\in \mathcal{F}$, we can check that
\[
h_k(x_S)=\int_{[0,1]^{k-|S|}} h_k(x_Z)\prod_{j\in Z\setminus S}\dd x_j,
\]
and
$$L_k=\int_{[0,1]^{|S|}} h_k(x_S)\prod_{i\in S}\dd x_i.$$

   To show the weighted-KNRS property of $H$, we need to introduce the following random process to build a random vector $X=(X_1,X_2,\ldots,X_n)\in [0,1]^n$. 
   
   \textbf{Step 1}: Arbitrarily choose $(X_{u_1},X_{u_2},\ldots,X_{u_k})=(x_{u_1},x_{u_2},\ldots,x_{u_k})\in [0,1]^k$ with probability density 
   $$\pr_{X_R}(x_R):=\frac{h_k(x_R)}{L_k}.$$
   
   \textbf{Step 2}: For each pair $(Y,Z)\in E(\mathcal{T})$ with $Y$ being the father of $Z$ in $\mathcal{T}$, 
   the probability density of $X_{Z\setminus Y}=x_{Z\setminus Y}$ conditioning on $X_{Y\cap Z}=x_{Y\cap Z}$ is 
   \[
   \pr_{X_{Z\setminus Y}|X_{Y\cap Z}}(x_{{Z\setminus Y}}|x_{Y\cap Z}):=\frac{\prod_{u\in Z\setminus Y} f(x_{u}) \cdot \prod_{\{a,b\}\in \binom{Z}{2}\setminus\binom{Y\cap Z}{2}}  W(x_{a},x_{b})}{t_{Y\cap Z}(H[Z],f,W;x_{Y\cap Z})}.
   \]
   At a point $x_{[n]}=(x_{1},x_{2},\ldots,x_{n})\in [0,1]^n$, the probability density $\pr(x_{[n]})$ is defined as
   \[
   \pr(x_{[n]})=\pr_{X_R}(x_R)\cdot \prod_{(Y, Z)\in E(\mathcal{T})}\pr_{X_{Z\setminus Y}|X_{Y\cap Z}}(x_{{Z\setminus Y}}|x_{Y\cap Z}).
   \]
According to the definitions, we can see that 
   \begin{equation}\label{eq:h-lambda}
    \pr_{X_{Z\setminus Y}|X_{Y\cap Z}}(x_{{Z\setminus Y}}|x_{Y\cap Z}) \cdot h_k(x_{Y\cap Z})= h_k(x_{Z}) 
   \end{equation}
for each edge $(Y,Z)\in E(\mathcal{T})$ with $Y$ being the father of $Z$.
\begin{claim}\label{cl:v}
    For any $x\in[0,1]$ and any $S\subseteq Z\in \mathcal{F}$, the probability density of the marginal distribution of $X_S$ satisfies 
    \[
    \pr_{X_S}(x_S)=\frac{h_k(x_S)}{L_k}.
    \]
\end{claim}
\begin{proof}
Note that for each pair $(Y,Z)\in E(\mathcal{T})$, there holds
\[
\int_{[0,1]^{|Z\setminus Y|}} \pr_{X_{Z\setminus Y}|X_{Y\cap Z}}(x_{{Z\setminus Y}}|x_{Y\cap Z}) \prod_{i\in Z\setminus Y} \dd x_i =1.
\]
If $S\subseteq R$, then 
\begin{align*}
     \pr_{X_S}(x_S)=&\int_{[0,1]^{n-|S|}} \pr(x_{[n]}) \prod_{i\in {[n]}\setminus S} \dd x_i\\
     =&\int_{[0,1]^{k-|S|}} \pr_{X_R}(x_R)\prod_{i\in R\setminus S} \dd x_i \\
     =&\int_{[0,1]^{k-|S|}}\frac{h_k(x_R)}{L_k}\prod_{i\in R\setminus S} \dd x_i =\frac{h_k(x_S)}{L_k}.
\end{align*}

Now assume that $R=Z_0$, $S\subseteq Z_t\in \mathcal{F}$ and $Z_0Z_1\cdots Z_t$ is a shortest path in $\mathcal{T}$ from $R$ to $Z_t$ with $t\geq 1$. Set $S_i=Z_i\cap Z_{i+1}$ for  all $i\in [0,t-1]$. Set $$U:=V(H)\setminus \bigcup_{i=0}^t Z_i$$
and
\begin{center}
   $M_i:=\displaystyle{\bigcup_{j=i}^t Z_j}\quad$ for all $i$ with $0\leq i \leq t$.
\end{center}

We firstly integrate the function $\pr(x_{[n]})$ with respect to the variables $\{x_b: b\in U\}$. Thus
\[
    \pr_{X_{M_0}}(x_{M_0})=\int_{[0,1]^{|U|}} \pr(x_{[n]}) \prod_{b\in U} \dd x_b=\frac{h_k(x_R) }{L_k}\cdot \prod_{i=0}^{t-1}\pr_{X_{Z_{i+1}\setminus Z_i}|X_{S_i}}(x_{Z_{i+1}\setminus Z_i}|x_{S_i})
    \]
    Recall the definition of tree-decomposition. The set $Z_i\setminus S_{i}$ is disjoint with $Z_j$ for all $j\in [i+1,t]$. By integrating with respect to the variables $\{x_a:a\in Z_0\setminus S_0\}$, we get
    \begin{align*}
 \pr_{X_{M_1}}(x_{M_{1}})=& \int_{[0,1]^{|Z_0\setminus S_0|}} \pr_{X_{M_0}}(x_{M_{0}})\prod_{a\in Z_0\setminus S_0}\dd x_a\\
    =&{\int_{[0,1]^{|R\setminus S_0|}}  \frac{h_{k}(x_{R})}{L_k}\prod_{a\in R\setminus S_0}\dd x_a} \cdot \prod_{i=0}^{t-1}\pr_{X_{Z_{i+1}\setminus Z_i}|X_{S_i}}(x_{Z_{i+1}\setminus Z_i}|x_{S_i})\\
    =& \frac{h_{k}(x_{S_0})}{L_k}\cdot \prod_{i=0}^{t-1}\pr_{X_{Z_{i+1}\setminus Z_i}|X_{S_i}}(x_{Z_{i+1}\setminus Z_i}|x_{S_i})\\
    =& \frac{h_{k}(x_{S_0})}{L_k}\cdot \pr_{X_{Z_{1}\setminus Z_0}|X_{S_0}}(x_{Z_1\setminus Z_0}|x_{S_0})\cdot \prod_{i=1}^{t-1}\pr_{X_{Z_{i+1}\setminus Z_i}|X_{S_i}}(x_{Z_{i+1}\setminus Z_i}|x_{S_i})\\
    =& \frac{h_{k}(x_{Z_1})}{L_k}\cdot \prod_{i=1}^{t-1}\pr_{X_{Z_{i+1}\setminus Z_i}|X_{S_i}}(x_{Z_{i+1}\setminus Z_i}|x_{S_i})
    \end{align*}
    The last line is obtained according to (\ref{eq:h-lambda}). By repeating the integration argument, we get
\begin{align*}
\pr_{X_{M_j}}(x_{M_{j}})=\frac{h_{k}(x_{Z_j})}{L_k}\cdot \prod_{i=j}^{t-1}\pr_{X_{Z_{i+1}\setminus Z_i}|X_{S_i}}(x_{Z_{i+1}\setminus Z_i}|x_{S_i}) \quad \text{for all $1\leq j\leq t-1$}.
\end{align*}
Hence, by (\ref{eq:h-lambda}), we get
\begin{align*}
    \pr_{X_{Z_t}}(x_{Z_t})=\pr_{X_{M_t}}(x_{M_t})=& \int_{[0,1]^{|Z_{t-1}\setminus S_{t-1}|}} \pr_{X_{M_{t-1}}}(x_{M_{t-1}})\prod_{a\in Z_{t-1}\setminus S_{t-1}}\dd x_a\\
    =& \int_{[0,1]^{|Z_{t-1}\setminus S_{t-1}|}} \frac{h_{k}(x_{Z_{t-1}})}{L_k}\cdot \frac{h_{k}(x_{Z_t})}{h_{k}(x_{S_{t-1}})}\prod_{a\in Z_{t-1}\setminus S_{t-1}}\dd x_a\\
    =& \frac{h_{k}(x_{Z_{t}})}{L_k}.
\end{align*}
Finally,
\begin{align*}
  \pr_{X_S}(x_S)=\int_{[0,1]^{k-|S|}} \pr_{X_{Z_t}}(x_{Z_t}) \prod_{a\in Z_t\setminus S }\dd x_a
    =\frac{1}{L_k}\int_{[0,1]^{k-|S|}} h_k(x_{Z_t}) \prod_{u\in Z_t\setminus S } \dd x_u=\frac{h_k(x_S)}{L_k}.
\end{align*}

\end{proof}
\begin{claim}\label{cl:t-log-cap}
The following holds.
\[
\log t(H,\textbf{f},W)
    \geq \log L_k+\sum_{(Y,Z)\in E(\mathcal{T})} \log \frac{L_k}{L_{|Y\cap Z|}}.
\]
\end{claim}
\begin{proof}
Note that \[
t(H,\textbf{f},W)=L_k\cdot\int_{[0,1]^{n}} \pr(x_{[n]})\cdot  \prod_{(Y,Z)\in E(\mathcal{T})} t_{Y\cap Z}(H[Z],f,W;x_{Y\cap Z})\prod_{v\in V(H)}\frac{f_v(x_v)}{f(x_v)}\prod_{a\in V(H)}\dd x_a.
\]
For $(Y,Z)\in E(\mathcal{T})$, define
\[
Q_{Y\cap Z}:=\int_{[0,1]^{n}} \pr(x_{[n]})\cdot \log t_{Y\cap Z}(H[Z],f,W;x_{Y\cap Z})\prod_{a\in V(H)}\dd x_a
\]
and
\[
Q:=\int_{[0,1]^{n}} \pr(x_{[n]})\cdot \sum_{v\in V(H)}\log \frac{f_v(x_v)}{f(x_v)}\prod_{a\in V(H)}\dd x_a.
\]
By Jensen's Inequality, we get
\begin{align*}
\log t(H,\textbf{f},W)
\geq \log L_k +\sum_{(Y,Z)\in E(\mathcal{T})} Q_{Y\cap Z}+Q.
\end{align*}
According to Claim \ref{cl:v}, for each $v\in V(H)$, we get
$$\int_{[0,1]^{n-1}} \pr(x_{[n]})\prod_{[n]\setminus \{v\}}\dd x_a=\pr_{X_v}(x_v)=\frac{h_k(x_v)}{L_k}.$$ Recall that $f(x)=\prod_{a\in V(H)} f_a(x)^\frac{1}{n}$. We get
\begin{align*}
    Q&=\sum_{v\in V(H)}\int_0^1 \frac{h_k(x_v)}{L_k}\cdot \log \frac{f_v(x_v)}{f(x_v)}\dd x_v\\
&=\sum_{v\in V(H)}\int_0^1 \frac{h_k(x_v)}{L_k}\cdot \log f_v(x_v)\dd x_v-\frac{1}{n}\sum_{v\in V(H)}\int_0^1 \frac{h_k(x_v)}{L_k}\cdot \sum_{a\in V(H)}\log f_a(x_v)\dd x_v\\
&=\sum_{v\in V(H)}\int_0^1 \frac{h_k(x)}{L_k}\cdot \log f_v(x)\dd x-\int_0^1 \frac{h_k(x)}{L_k}\cdot \sum_{a\in V(H)}\log f_a(x)\dd x=0.
\end{align*}
For an edge $(Y,Z)\in E(\mathcal{T})$, assume that $Y\cap Z=S$ and $|S|=s$. Apply the Jensen's Inequality once more, we get
\begin{align*}
   Q_{Y\cap Z}
    &=-\int_{[0,1]^s} \frac{h_{k}(x_{S})}{L_k}\cdot \log \frac{1}{t_{S}(H[Z],f,W;x_{S})}\prod_{v\in S}\dd x_v\\
    &\geq -\log\int_{[0,1]^s}\frac{h_{k}(x_{S})}{L_k}\cdot\frac{1}{t_{S}(H[Z],f,W;x_{S})}\prod_{v\in S}\dd x_v\\
    &=-\log\int_{[0,1]^s}\frac{h_{s}(x_{S})}{L_k}\prod_{v\in S}\dd x_v=\log \frac{L_k}{L_s}.
\end{align*}
This completes the proof of Claim \ref{cl:t-log-cap}.
\end{proof}
According to Lemma \ref{lem:clique}, for every integer $s\in[1,k-1]$, there holds
$$
\frac{L_{s+1}}{L_s}\geq p^{s}\cdot \frac{L_{1}}{L_0}=p^s\cdot L_1.
$$
Therefore 
\begin{align*}
    \frac{L_k}{L_s}&=\frac{L_k}{L_{k-1}}\cdot \frac{L_{k-1}}{L_{k-2}}\cdot \cdots \cdot \frac{L_{s+1}}{L_s}\geq p^{\sum_{j=s}^{k-1}j}L_1^{k-s}=p^{\binom{k}{2}-\binom{s}{2}}\cdot L_1^{k-s}
\end{align*}
and $L_k\geq p^{\binom{k}{2}}\cdot L_1^{k}$. From Claim \ref{cl:t-log-cap}, we get
\begin{align*}
    &\log t(H,\textbf{f},W)\\
\geq& \log L_k+ \sum _{(Y,Z)\in E(\mathcal{T})} \log \frac{L_k}{L_{|Y\cap Z|}}\\
\geq &\binom{k}{2}\log p + k\log L_1+\sum_{(Y,Z)\in E(\mathcal{T})} \left[\left(\binom{k}{2}-\binom{|Y\cap Z|}{2}\right)\log p +(k-|Y\cap Z|)\log L_1\right]\\
=&e(H)\log p+ |V(H)|\log L_1.
\end{align*}
Recall that $L_1=\displaystyle{\int_0^1 \prod_{i\in V(H)} f_i(x)^{\frac{1}{n}} \dd x}$. We get 
\[t(H,\textbf{f},W)\geq p^{e(H)}\left(\int_0^1 \prod_{i\in V(H)} f_i(x)^{\frac{1}{n}} \dd x\right)^{n}.\]
This completes the proof.
\end{proof}
A graph $H$ is called {\it chordal} if every cycle of length at least $4$ has a chord. It is known from \cite{blair_introduction_1993} (Page 10) that a finite graph $H$ is chordal if and only if it has a tree-decomposition $(\mathcal{F},\mathcal{T})$ such that $\{H[Y]: Y\in \mathcal{F}\}$ is the set of all maximal cliques of $H$. Therefore, we obtain the following corollary.
\begin{cor}\label{cor:chordal}
Each chordal graph, in which every two maximal cliques of distinct orders intersect in at most one vertex, is weighted-KNRS. In particular, each chordal graph of clique number at most $3$ is weighted-KNRS.
\end{cor}
\begin{proof}
  Let $\mathcal{H}$ be the family of chordal graphs satisfying the property that every two maximal cliques of distinct orders intersect in at most one vertex. We will prove that each $H\in \mathcal{H}$ is weighted-KNRS by induction on $|V(H)|$.   
  
  Let $(\mathcal{F},\mathcal{T})$ be a tree-decomposition of a chordal graph $H$ such that $\{H[Y]: Y\in \mathcal{F}\}$ is the set of all maximal cliques of $H$. According to Lemma\ref{lem:disjoint}, we may assume that $H$ is connected, and therefore $|Y\cap Z|\geq 1$ for each edge $(Y,Z)\in E(\mathcal{T})$.
  If $|Y|=|Z|$ for each $(Y,Z)\in E(\mathcal{T})$, then $H$ is weighted-KNRS by Theorem \ref{thm:k-chordal}. Otherwise, there are 
  $(Y,Z)\in E(\mathcal{T})$ such that $|Y|\neq |Z|$. Note that $H[Y]$ and $H[Z]$ are maximal cliques of $H$ and $H\in \mathcal{H}$. We have $|Y|\geq 2$, $|Z|\geq 2$ and $|Y\cap Z|=1$. We may assume that $Y\cap Z=\{v\}$. According to the definition of tree-decomposition, it is not hard to see that $v$ is a cut vertex of $H$. Therefore $H$ is obtained by gluing two chordal graphs $H_1,H_2\in \mathcal{H}$ on the vertex $v$.
  
  By the induction hypothesis, both $H_1$ and $H_2$ are weighted-KNRS. Applying Theorem \ref{thm:glue-v}, we see that $H$ is also weighted-KNRS.
\end{proof}
\section{Conclusion and Remarks}
In this paper, we investigate the KNRS conjecture by introducing two stronger properties: weighted-KNRS and KNRS-smooth. We established a concentration lemma for locally dense graphons via the weighted-homomorphism density of weighted-KNRS graphs. Building on these definitions and Lemmas developed around, we obtain several new families of KNRS graphs. The definition of KNRS-smoothness may admit more general formulations, which we do not pursue here; the present versions suffice for our purposes. We also formulate the following conjecture, which extends the scope of the original KNRS conjecture. 
\begin{conjecture}
    Every graph is weighted-KNRS.
\end{conjecture}
\noindent\textbf{AI Use Statement}: This project has spanned more than two years, with progress accelerated this year due to the use of AI. AI assistance contributed in the following ways.
First, it ruled out multiple speculative attempts at an early stage. For instance, while establishing the smoothness of an $s$-edge-path in a $t$-edge-cycle, we obtained (see Lemma \ref{lem:paths}($i$)) the following when $t=s+1$.
$$\int_{\{x:P_{k+1}(x,y;W)>0\}}\frac{P_k(x,y;W)}{P_{k+1}(x,y;W)}\dd x \leq \frac{1}{p}$$ for all $y\in [0,1]$. We then conjectured the natural generalization
$$\int_{\{x:P_{t}(x,y;W)>0\}}\frac{P_s(x,y;W)}{P_{t}(x,y;W)}\dd x \leq \left(\frac{1}{p}\right)^{t-s}$$ for all $y\in [0,1]$ and any integers $t>s\geq 1$. AI, however, identified a counterexample to this guess.
Second, it inspired the formulation of new definitions. Lemma \ref{lem:vertex-key-negative} was originally established only for cliques and later extended to vertex-transitive KNRS graphs. When we asked AI what graphs $H$, other than vertex-transitive KNRS graphs, satisfy a similar inequality as the following for $K_2$ $$\int_0^1\int_0^1 f(x)W(x,y)g(y)\dd x\dd y\geq p\cdot \left(\int_0^1 \sqrt{f(x)g(x)}\dd x\right)^2,$$ 
AI responded that it could not name additional examples, but observed that if both $H_1$ and $H_2$ satisfy a similar inequality, then also the graph obtained by gluing $H_1$ and $H_2$ on a vertex. This observation prompted us to define a stronger property than KNRS, which we term weighted-KNRS.
Third, AI helped rephrase existing proofs into an alternative framework. This arose when we sought a probabilistic proof of Theorem \ref{thm:k-chordal} on graphons, following the spirit of the earlier entropy-based argument in \cite{lee_graph_2021} for $K_k$-decomposable graphs.
Fourth, AI suggested relevant references, including the work \cite{blair_introduction_1993}, which gives a characterization of chordal graphs precisely suited for our purpose.
Finally, AI assisted in polishing the manuscript. It is difficult to fully separate AI’s contributions from our own, and the author takes full responsibility for all results and text in this paper.
\bibliographystyle{abbrv}
\bibliography{ref}
\end{document}